\documentclass[%
  aip,cha,
  amsmath,amssymb,
  reprint,floatfix,
]{revtex4-2}

\usepackage[utf8]{inputenc}
\usepackage[T1]{fontenc}
\usepackage{lmodern}
\input{glyphtounicode}
\usepackage{graphicx}
\graphicspath{{figures/}}
\usepackage{bm}
\usepackage{mathtools,amsthm}
\usepackage{booktabs}
\usepackage{tabularx}
\usepackage{enumitem}

\theoremstyle{plain}
\newtheorem{theorem}{Theorem}
\newtheorem{proposition}{Proposition}
\newtheorem{corollary}{Corollary}
\theoremstyle{definition}
\newtheorem{definition}{Definition}

\theoremstyle{remark}
\newtheorem{remark}{Remark}

\newcommand{\eigmin}{\operatorname{eig}_{\min}}

\newcommand{\diag}{\operatorname{diag}}
\newcommand{\spec}{\operatorname{spec}}
\newcommand{\xt}{\tilde{\mathbf{x}}}

\begin{document}

\title[Logistic Linearization of Gene Regulatory Networks]{%
  Logistic Linearization of Gene Regulatory Networks:\\[2pt]
  Affine Approximations, Error Bounds, and Bifurcation Analysis}

\author{I.~Belgacem}
\email{ismail.belgacem.81@gmail.com}
\affiliation{Independent researcher, Mezaourou, Ghazaouet, Tlemcen 13421, Algeria}

\date{\today}

\begin{abstract}
Models of gene regulatory networks describe how each gene is switched on or
off by proteins that other genes produce. These switches
are S-shaped regulation functions, so the models are nonlinear, and their
analysis and the design of synthetic circuits rely largely on simulation. We show how such a model
can be replaced, near the switching thresholds, by a linear model whose error
is known exactly. Each switch is written as a logistic function with the same
threshold, and the same slope there, as the usual Hill function. The
error of the straight-line approximation of a logistic switch then has an exact
closed form; it is of third order near the threshold and gives rigorous bounds
for switches combined by AND and OR logic. For any network whose regulation is
given by Boolean rules, the linear model is written directly from the wiring
diagram, and an exact identity gives the error of its steady state. For rings
of repressing genes, such as the repressilator, the linear model gives the
oscillation threshold and frequency in closed form; both are exact for the
nonlinear ring when its steady state lies at the thresholds. Benchmark
circuits show where the approximation is accurate and where it fails. Finally,
the linear model supports pole placement, linear--quadratic and robust
feedback design. For inducer inputs, which act
multiplicatively, we certify a region of initial states from which the
controlled nonlinear network returns to its target, and feedback suppresses
the oscillations of the repressilator.
\end{abstract}

\maketitle

\begin{quotation}
\noindent Mathematical models of gene regulatory networks describe how
proteins switch genes on and off. The switching laws are S-shaped curves,
which make the equations nonlinear and hard to analyze beyond case-by-case
computation. The usual choice, the Hill function, becomes cumbersome when its
steepness parameter is not an integer. This paper uses the logistic curve
instead, calibrated to the Hill curve at its midpoint, and replaces each switch
by a straight line whose error is known exactly. The whole network then
becomes a linear system whose coefficients are read off the wiring diagram,
with a guaranteed accuracy near the switching thresholds and an explicit
warning when the approximation breaks down. In ring-shaped circuits such as
the repressilator, this gives closed-form oscillation thresholds and
frequencies, and in synthetic circuits it lets standard control-engineering
tools design feedback that restores a target state or suppresses unwanted
oscillations, with a certified region of validity on the original nonlinear
model.
\end{quotation}

\section{Introduction}
\label{sec:intro}

Gene regulatory networks control how cells respond to signals, keep time and
take decisions, and synthetic biology builds new ones, such as oscillators and
switches, from characterized parts~\cite{elowitz2000synthetic,stricker2008fast,nielsen2016genetic}.
Mathematical models are used both to understand natural networks and to design
synthetic ones. These models are nonlinear, and outside small or highly
symmetric networks their analysis and the design of circuits rely mostly on
simulation. Linear models, by contrast, come with a complete set of tools:
their stability and oscillation thresholds follow from eigenvalues, and
feedback that steers them to a target is computed by standard methods of
control engineering. This paper asks when a gene network model can be replaced
by a linear one with a guaranteed error, so that these tools apply, and what
they then give.

The models considered are ordinary differential equations of the form
\begin{equation}
  \dot{x}_i=\kappa_i\,\Phi_i(\mathbf{x})-\gamma_i x_i,\qquad i=1,\dots,N,
  \label{eq:ode_0}
\end{equation}
where $x_i$ is the concentration of the product of gene $i$, $\kappa_i>0$ its
maximal production rate and $\gamma_i>0$ its degradation rate. The regulatory
function $\Phi_i$, with values between $0$ and $1$, gives the fraction of the
maximal production that is active at the current concentrations of the
regulators of gene~$i$. Each regulator acts as a switch: its effect is
half-maximal at a threshold concentration and changes fastest around it, with
a steepness that measures how sharp the switch is. The switches acting on a
gene are combined according to the logic of its promoter, for instance an AND
when two activators are both required and an OR when either
suffices~\cite{belgacem2026mbs}. Their nonlinearity carries the switch-like
behavior of gene regulation, and it is also what makes~\eqref{eq:ode_0} hard
to analyze. The present work belongs to a program that seeks closed-form,
parameter-explicit reductions of such models that remain amenable to
dynamical-systems analysis and feedback
design~\cite{de2004qualitative,casey2006piecewise,belgacem2013cdc,belgacem2018reduction,belgacem2020control}.

The standard switch is the Hill function, $x^n/(\theta^n+x^n)$ for activation
by a regulator of concentration $x$ with threshold $\theta$, and its
complement for repression~\cite{Alon_Appendix,santillan2008use}. Its
coefficient $n$ is a real number that measures cooperativity: $n=1$ gives a
Michaelis--Menten-type
saturation~\cite{Alon_Appendix,belgacem2012global,belgacem2013global}, $n>1$ a
steeper, sigmoidal response and $0<n<1$ a graded response that is steepest at
zero concentration. Fitted values usually lie between $1$ and $4$ and are
often not integers~\cite{Alon_Appendix}; they describe the shape of a measured
response rather than a binding mechanism~\cite{bottani2017hill}. In the
\textit{lac} system, for instance, repression by LacI at a single operator is
not cooperative, the strong cooperativity observed \textit{in vivo} comes from
DNA looping between
operators~\cite{oehler1990three,du2019enhancement,camsund2014design}, and the
coefficients $n\approx2$--$3$ usually quoted refer to the induction
response~\cite{ozbudak2004multistability,kuhlman2007combinatorial}.

Non-integer coefficients are harmless for modeling but make symbolic work less
convenient. The slope of the Hill function at zero concentration is infinite
for $0<n<1$ and zero for $n>1$, its antiderivative is a hypergeometric
function, and a non-integer power of a negative number is not real, so the
small negative values produced by numerical or stochastic integrators must be
guarded against. None of these is an obstruction, but each complicates
analysis and the automated evaluation of response functions over wide
parameter ranges, as required in genetic design
automation~\cite{nielsen2016genetic,rodrigo2013autobiocad,otero2016synbadm}.
At the other extreme, replacing the switches by step functions gives the
piecewise-linear models introduced by Glass and
Kauffman~\cite{glass1973logical} and developed extensively
since~\cite{gouze2002class,de2004qualitative,casey2006piecewise,grognard2007piecewise};
very steep sigmoids drive the dynamics towards these switching
systems~\cite{gedeon2017global}. Such models are discontinuous at the
thresholds, which calls for Filippov or hybrid solution
concepts~\cite{casey2006piecewise,belgacem2019zeno}, and their dynamics can be
rich, including chaos in ring
circuits~\cite{farcot2019chaos,belgacem2025chaos}. Ramp
functions~\cite{quee2021ramp} keep a piecewise structure with two breakpoints
per regulation, and comparisons of these modeling choices are given in
Ref.~\onlinecite{polynikis2009comparing}.

We use instead the logistic switch, the S-shaped function familiar from
statistics~\cite{berkson1953statistically} and neural-network approximation
theory~\cite{goebbels2020sharpness}, with the same threshold as the Hill
function and the same slope at the threshold; its steepness is then
$\lambda=n/\theta$ (Sec.~\ref{subsec:slope_matching}). It is not a correction
of the Hill model but a convenient alternative: it is defined for every
concentration, has a positive value and a finite slope at zero, and has
elementary antiderivatives and inverses. A Hill function is itself a logistic
function of the logarithm of the concentration. A modeling framework for
logistic gene networks, including the translation of Boolean rules into
products and combinations of switches used below, is given in
Ref.~\onlinecite{belgacem2026mbs}.

What makes the logistic switch suited to linearization is its symmetry about
the threshold: the response rises above one half exactly as it falls below it.
Its Taylor expansion at the threshold therefore has no quadratic term, and the
straight line through the threshold with the same slope approximates it to
third order. This holds at the threshold itself, which is also where the
switch is steepest, and in concentration units, in which degradation
in~\eqref{eq:ode_0} is linear. Replacing every switch of a network by this
straight line turns~\eqref{eq:ode_0} into a linear system, more precisely an
affine one, whose coefficients are read off the wiring diagram. The
approximation is good when the concentrations stay near the thresholds and
poor when a regulator is far from its threshold, and the paper quantifies both
cases.

The results are of four kinds. First, the error of the straight-line
approximation of a logistic switch has an exact closed form, which yields a
global third-order envelope with an asymptotically sharp constant
(Proposition~\ref{prop:error_bound}) and rigorous bounds for switches
combined by AND and OR (Propositions~\ref{prop:and_error}
and~\ref{prop:or_approx}). Second, for any logistic network whose rules are
written in disjunctive normal form, the affine model is given in closed form,
its matrix displays the signed regulatory graph, and an exact identity gives
the error of its equilibrium (Theorems~\ref{thm:dnf_linear}
and~\ref{thm:affine_grn} and Proposition~\ref{prop:eq_error}); this identity
explains the accuracy observed on three benchmark circuits. Third, for rings
of $N$ identical repressors, which include the repressilator, the affine model
gives in closed form the whole spectrum, the first instability, which is a
Hopf bifurcation for odd $N$ and a pitchfork bifurcation for even $N$, the
cascade of later instabilities and the oscillation frequency
(Proposition~\ref{prop:ring}). The threshold coincides with the classical
secant condition~\cite{tyson1978dynamics,thron1991secant}, and the results are
exact for the nonlinear ring when its equilibrium lies at the thresholds
(Corollary~\ref{cor:ring_exact}). Fourth, the affine model supports standard
feedback design. For inducer inputs, which act multiplicatively on
production, we identify the correct input matrix, compare pole placement,
linear--quadratic and $\mathcal{H}_\infty$ state feedback on the nonlinear
model, and certify a region of initial states from which the controlled
nonlinear network returns to its target (Theorem~\ref{thm:basin}); feedback
also suppresses the oscillations of the repressilator.

These results relate to earlier work as follows. Surrogates that are
piecewise linear or piecewise affine~\cite{glass1973logical,de2004qualitative,casey2006piecewise,grognard2007piecewise,gouze2002class}
trade smoothness for a combinatorial description of the state space; the
logistic substitution keeps the model smooth, and the reduction is
Jacobian-based with an explicit remainder. Shin and
Bleris~\cite{shin2010linear} showed that transfer-function and state-space
methods predict the behavior of gene network motifs; Chen et
al.~\cite{chen2008robust} designed robust $\mathcal{H}_\infty$ controllers by
fuzzy interpolation of several local linear models. We work instead with a
single affine model per operating point whose remainder is bounded in closed
form, and use the bound to certify the closed loop. Analytic Hopf thresholds
for two-gene Hill circuits were catalogued by Widder et
al.~\cite{widder2007hopf}; the repressilator~\cite{elowitz2000synthetic} was
analyzed with Hill functions by M\"uller et al.~\cite{mueller2006repressilator}
and Verdugo~\cite{verdugo2018hopf}; the dual-feedback oscillator of Stricker et
al.~\cite{stricker2008fast} has been modeled with delays by Joshi et
al.~\cite{joshi2020tunability}. For cyclic feedback loops of identical
first-order stages, the secant condition of Tyson and
Othmer~\cite{tyson1978dynamics} and Thron~\cite{thron1991secant} gives the
stability boundary, and Section~\ref{sec:ring} specializes it to logistic
rings. Earlier work by the author reduced high-dimensional
transcription--translation models by timescale separation or
concavity~\cite{belgacem2013cab,belgacem2014cdc,belgacem2014med,belgacem2018reduction}
and controlled negative feedback
loops~\cite{belgacem2020control,chambon2020qualitative}; here the reduced
dynamics are linearized with an explicit, third-order remainder.

The paper is organized as follows. Section~\ref{sec:logistic} introduces the
logistic functions and their matching to Hill functions.
Section~\ref{sec:approx} proves the error identity and the bounds for AND and
OR combinations. Section~\ref{sec:linearization} derives the affine reduction
and the equilibrium error identity, and Sec.~\ref{sec:benchmarks} tests it on
three circuits. Section~\ref{sec:ring} analyzes rings of repressors.
Section~\ref{sec:control} develops feedback design and the certified region of
attraction, and Sec.~\ref{sec:conclusion} concludes.
Appendix~\ref{app:boolean_logistic} recalls the Boolean-to-logistic
translation that produces the disjunctive normal form used throughout.

\section{Logistic regulation functions}
\label{sec:logistic}

\subsection{Definitions and basic properties}
\label{subsec:definitions}

\begin{definition}[Activation]
\label{def:fplus}
For a threshold $\theta$ and a steepness $\lambda>0$,
\begin{equation}
  f^+(x;\theta,\lambda)=\frac{1}{1+e^{-\lambda(x-\theta)}}.
  \label{eq:fplus}
\end{equation}
\end{definition}

\begin{definition}[Repression]
\label{def:fminus}
\begin{equation}
  f^-(x;\theta,\lambda)=\frac{1}{1+e^{\lambda(x-\theta)}}=1-f^+(x;\theta,\lambda).
  \label{eq:fminus}
\end{equation}
\end{definition}

\begin{figure*}[t]
  \centering
  \includegraphics[width=\textwidth]{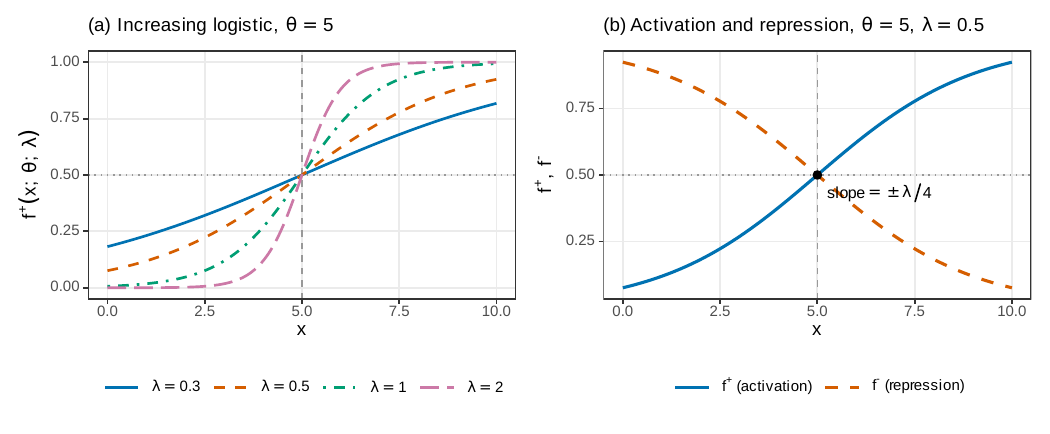}
  \caption{Logistic regulation functions.
    (a)~Activation $f^+(x;\theta,\lambda)$ for $\theta=5$ and
    $\lambda\in\{0.3,0.5,1,2\}$.
    (b)~Activation $f^+$ and repression $f^-=1-f^+$ for $\theta=5$,
    $\lambda=0.5$. Both equal $\tfrac12$ at $x=\theta$, where their slope
    $\pm\lambda/4$ is maximal in absolute value, Eq.~\eqref{eq:selfref}.}
  \label{fig:logistic}
\end{figure*}

Both functions are smooth on $\mathbb{R}$, strictly monotone, take values in
$(0,1)$ and equal $\tfrac12$ at $x=\theta$ (Fig.~\ref{fig:logistic}). Their
derivatives are polynomials in the functions themselves,
\begin{equation}
  \frac{df^\pm}{dx}=\pm\lambda\,f^\pm(1-f^\pm),
  \label{eq:selfref}
\end{equation}
so $|df^\pm/dx|\le\lambda/4$ on $\mathbb{R}$, with equality only at $x=\theta$.
They have elementary antiderivatives,
$\int f^+dx=\lambda^{-1}\ln\bigl(1+e^{\lambda(x-\theta)}\bigr)$ and
$\int f^-dx=-\lambda^{-1}\ln\bigl(1+e^{-\lambda(x-\theta)}\bigr)$, and the
inverse $x=\theta+\lambda^{-1}\ln\bigl(y/(1-y)\bigr)$ for $y\in(0,1)$. With
the signed deviation $s=x-\theta$ for $f^+$ and $s=\theta-x$ for $f^-$, both
reduce to the single function
\begin{equation}
  f(s;\lambda)=\frac{1}{1+e^{-\lambda s}}=\tfrac12+\tfrac12\tanh\!\bigl(\tfrac{\lambda s}{2}\bigr),
  \label{eq:f_tanh}
\end{equation}
which satisfies $f(s;\lambda)+f(-s;\lambda)=1$.

\subsection{Slope matching with Hill functions}
\label{subsec:slope_matching}

The increasing Hill function satisfies $h^+(\theta;\theta,n)=\tfrac12$ and
$dh^+/dx|_{x=\theta}=n\theta^{2n-1}/(2\theta^n)^2=n/(4\theta)$, whereas
$df^+/dx|_{x=\theta}=\lambda/4$. Equating the two slopes gives
\begin{equation}
  \lambda=\frac{n}{\theta},
  \label{eq:slope_match}
\end{equation}
and the same rule follows for the decreasing pair $h^-$, $f^-$. The
derivation holds for every real $n>0$. With this
choice the two functions agree in value and slope at $x=\theta$. Setting
$\lambda=n$ instead mis-scales the slope by the factor $\theta$. Note that
$\lambda$ has the dimension of an inverse concentration; the quantity that
controls the accuracy of every approximation below is the dimensionless
product
\begin{equation}
  \lambda\,|x-\theta|=n\,\frac{|x-\theta|}{\theta},
  \label{eq:dimensionless}
\end{equation}
i.e.\ $n$ times the relative deviation from the threshold, which does not
depend on the concentration unit.

The matching point $\theta$ is the half-maximal point of $h^+$ for every $n$,
but not its inflection point: since $d^2h^+/dx^2=-n/(4\theta^2)<0$ at
$x=\theta$ (Table~\ref{tab:hill_vs_logistic}), the Hill function is already
concave there, and for $0<n\le1$ it is steepest at $x=0$. For the logistic
function, $\theta$ is at once the half-maximal point, the inflection point and
the point of maximal slope, for every $\lambda$, so linearizing at the
threshold and linearizing at the steepest point are the same operation.

A Hill function is itself a logistic
function in logarithmic coordinates,
$h^+(x;\theta,n)=f\bigl(\ln(x/\theta);n\bigr)$; the slope-matched logistic is
its first-order counterpart in the concentration $x$, which is the natural
variable of the linear degradation term in~\eqref{eq:ode_0}.

\subsection{Comparison with Hill functions}
\label{subsec:hill_comparison}

Table~\ref{tab:hill_vs_logistic} lists the properties used in this paper. The
differences are differences of convenience. The positive value
$f^+(0)=1/(1+e^{n})$ is a basal leak that a Hill model can also include
explicitly; the hypergeometric antiderivative of the Hill function is
elementary whenever $n$ is rational (Chebyshev's theorem on binomial
differentials), but the elementary expression grows in length with the
denominator of $n$; and the singular or vanishing slope of $h^+$ at $x=0$ only
matters at states where a regulator is absent.

The two functions agree to first order at $\theta$ and separate away from it,
most at small concentrations, where $h^+$ tends to $0$ and $f^+$ to
$1/(1+e^{n})$. For small $n$, and in particular for $0<n\le1$, the
slope-matched logistic function is therefore a surrogate of the Hill function
only near the threshold.

\begin{table*}[t]
\caption{Properties of the Hill activation function and of the slope-matched
  logistic activation function ($\lambda=n/\theta$). The repressing versions
  follow from $h^-=1-h^+$ and $f^-=1-f^+$.}
\label{tab:hill_vs_logistic}
\begin{ruledtabular}
\begin{tabular}{lll}
Property & Hill $h^+(x;\theta,n)=x^n/(\theta^n+x^n)$ & Logistic $f^+(x;\theta,\lambda)$, $\lambda=n/\theta$\\
\colrule
Real-valued domain & $x\ge0$ (non-integer $n$) & $x\in\mathbb{R}$\\
Value at $x=0$ & $0$ & $1/(1+e^{n})>0$\\
Slope at $x=0$ & $+\infty$ ($n<1$), $1/\theta$ ($n=1$), $0$ ($n>1$) & $\lambda e^{n}/(1+e^{n})^2$, finite and positive\\
Value and slope at $x=\theta$ & $\tfrac12$, $n/(4\theta)$ & $\tfrac12$, $\lambda/4=n/(4\theta)$\\
Second derivative at $x=\theta$ & $-n/(4\theta^2)$ & $0$\\
Antiderivative from $0$ & $x\bigl[1-{}_2F_1\bigl(1,\tfrac1n;1+\tfrac1n;-(x/\theta)^n\bigr)\bigr]$ & $\lambda^{-1}\ln\bigl[(1+e^{\lambda(x-\theta)})/(1+e^{-\lambda\theta})\bigr]$\\
Inverse on $(0,1)$ & $\theta\,\bigl(y/(1-y)\bigr)^{1/n}$ & $\theta+\lambda^{-1}\ln\bigl(y/(1-y)\bigr)$\\
Approach to $1$ as $x\to\infty$ & algebraic, $1-h^+\sim(\theta/x)^n$ & exponential, $1-f^+\sim e^{-\lambda(x-\theta)}$\\
Natural variable & $\ln(x/\theta)$ & $x-\theta$\\
\end{tabular}
\end{ruledtabular}
\end{table*}

\section{Affine approximation of logistic factors}
\label{sec:approx}

\subsection{Exact error identity and cubic envelope}
\label{subsec:error_bound}

\begin{proposition}[Error of the affine surrogate]
\label{prop:error_bound}
Let $f(s;\lambda)=1/(1+e^{-\lambda s})$ with $s,\lambda\in\mathbb{R}$.
\begin{enumerate}[label=\textup{(\roman*)},leftmargin=*]
\item \textup{(Exact identity.)}
\begin{equation}
  f(s;\lambda)-\Bigl(\tfrac12+\tfrac{\lambda s}{4}\Bigr)
  =\tfrac12\Bigl[\tanh\!\Bigl(\tfrac{\lambda s}{2}\Bigr)-\tfrac{\lambda s}{2}\Bigr],
  \label{eq:exact_identity}
\end{equation}
which has the sign opposite to $\lambda s$. Equivalently,
\begin{equation}
  \Bigl|f(s;\lambda)-\tfrac12-\tfrac{\lambda s}{4}\Bigr|
  =g\bigl(|\lambda s|\bigr),
  \label{eq:exact_abs}
\end{equation}
where $g(v)\coloneqq\tfrac12\bigl(\tfrac{v}{2}-\tanh\tfrac{v}{2}\bigr)$ is
increasing on $[0,\infty)$.
\item \textup{(Global cubic envelope.)}
\begin{equation}
  \Bigl|f(s;\lambda)-\tfrac12-\tfrac{\lambda s}{4}\Bigr|\le\frac{|\lambda s|^3}{48}.
  \label{eq:error_bound}
\end{equation}
\item \textup{(Sharpness.)} The ratio of the two sides of~\eqref{eq:error_bound}
tends to $1$ as $\lambda s\to0$.
\item \textup{(Odd Taylor structure.)}
\begin{equation}
  f(s;\lambda)=\tfrac12+\tfrac{\lambda s}{4}-\tfrac{(\lambda s)^3}{48}
  +\tfrac{(\lambda s)^5}{480}-\cdots,
  \label{eq:logistic_full_taylor}
\end{equation}
with all even-order coefficients equal to zero.
\end{enumerate}
\end{proposition}

\begin{proof}
Identity~\eqref{eq:exact_identity} follows from~\eqref{eq:f_tanh}. Since
$\tanh v<v$ for $v>0$ and $\tanh v>v$ for $v<0$, its sign is opposite to that
of $\lambda s$, and~\eqref{eq:exact_abs} follows; $g'(v)=\tfrac14\tanh^2(v/2)\ge0$.
For~(ii), $v-\tanh v=\int_0^v\tanh^2t\,dt\le\int_0^v t^2\,dt=v^3/3$ for
$v\ge0$, because $|\tanh t|\le|t|$; with $v=|\lambda s|/2$ this gives
$g(|\lambda s|)\le\tfrac12\cdot|\lambda s|^3/24$. For~(iii), the expansion
$v-\tanh v=v^3/3-2v^5/15+O(v^7)$ gives
$g(|\lambda s|)=|\lambda s|^3/48-|\lambda s|^5/480+O(|\lambda s|^7)$. Part~(iv)
follows from the Taylor series of $\tanh$, which is odd; equivalently, it
expresses $f(s)+f(-s)=1$.
\end{proof}

\begin{figure*}[t]
  \centering
  \includegraphics[width=\textwidth]{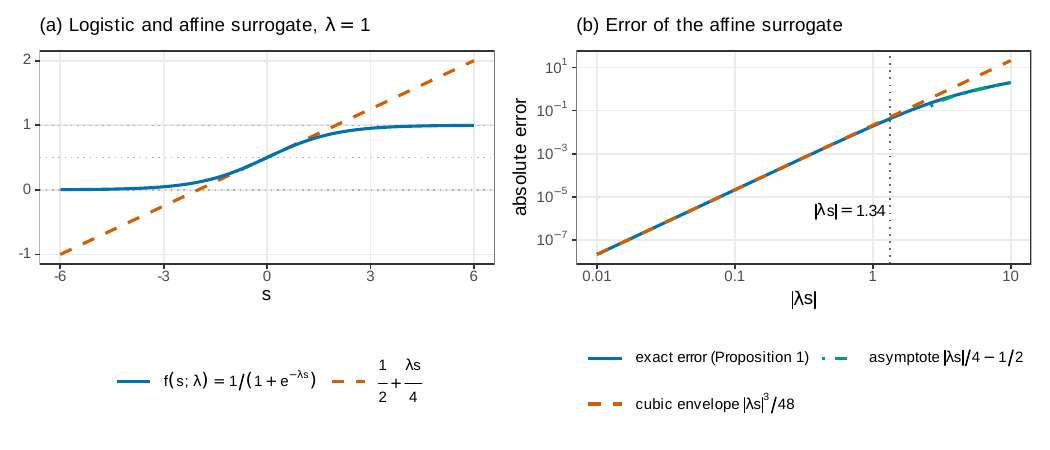}
  \caption{Affine surrogate of the logistic function
    (Proposition~\ref{prop:error_bound}).
    (a)~$f(s;\lambda)$ and $\tfrac12+\tfrac{\lambda s}{4}$ for $\lambda=1$.
    (b)~Exact error $g(|\lambda s|)$ of Eq.~\eqref{eq:exact_abs}, cubic
    envelope $|\lambda s|^3/48$ and linear asymptote $|\lambda s|/4-\tfrac12$
    (Remark~\ref{rem:outside_cubic}). The dotted line marks the window
    $|\lambda s|=1.34$ of Remark~\ref{rem:window}.}
  \label{fig:prop_envelopes}
\end{figure*}

\begin{remark}[Outside the cubic regime]
\label{rem:outside_cubic}
For $|\lambda s|\to\infty$, Eq.~\eqref{eq:exact_abs} gives
$g(|\lambda s|)=\tfrac{|\lambda s|}{4}-\tfrac12+\tfrac12\bigl(1-\tanh\tfrac{|\lambda s|}{2}\bigr)\sim\tfrac{|\lambda s|}{4}-\tfrac12$:
the error grows linearly, not cubically, and the envelope~\eqref{eq:error_bound}
becomes conservative (Fig.~\ref{fig:prop_envelopes}). Whenever fidelity at
moderate $|\lambda s|$ matters, the exact expression~\eqref{eq:exact_abs}
should be used; we do so in Secs.~\ref{sec:benchmarks} and~\ref{subsec:basin}.
\end{remark}

\begin{remark}[Validity window]
\label{rem:window}
The envelope~\eqref{eq:error_bound} stays below $5\%$ of the range of $f$ when
$|\lambda s|\le(48\times0.05)^{1/3}\approx1.34$; the exact error at the edge of
this window is $g(1.34)\approx0.042$. By~\eqref{eq:dimensionless}, the window
is $|x-\theta|\le1.34\,\theta/n$, i.e.\ $\pm0.67$ for $(\theta,n)=(1,2)$ and
$\pm3.35$ for $(\theta,n)=(5,2)$, in the units of $x$. Steeper or more
saturated regulation shrinks the window in proportion to $\theta/n$.
The window contains the origin exactly when $n\le1.34$; the affine part then
follows $f^\pm$ down to $x=0$, within $g(n)$ ($0.0025$ for $n=0.5$, $0.019$ for
$n=1$). For $n>1.34$ the origin lies outside the window, and for $n>2$ the
affine part leaves $[0,1]$ there: at $x=0$ it equals $(2-n)/4<0$ for an
activator and $(2+n)/4>1$ for a repressor. The affine model is a model near the
thresholds, not near the origin; Remark~\ref{rem:B_distinction} shows what goes
wrong when its constant part, read at $x=0$, is used as an input matrix.
\end{remark}

\begin{remark}[Comparison with Hill expansions]
\label{rem:hill_expansion}
At the midpoint, a direct expansion gives
\begin{equation}
  \begin{aligned}
  h^+(x;\theta,n)={}&\tfrac12+\tfrac{n}{4\theta}(x-\theta)\\
  &-\tfrac{n}{8\theta^2}(x-\theta)^2+O\bigl((x-\theta)^3\bigr),
  \end{aligned}
  \label{eq:hill_midpoint}
\end{equation}
so the slope-matched affine approximations of $h^+$ and $f^+$ coincide, but
the Hill function leaves a quadratic residual. In the variable $\ln(x/\theta)$
the Hill function has the same odd structure as the logistic one,
$h^+=\tfrac12+\tfrac{n}{4}\ln(x/\theta)+O\bigl((n\ln(x/\theta))^3\bigr)$, but
this expansion is affine in $\ln x$, not in $x$, and is useful only where
$|n\ln(x/\theta)|$ is small: its affine part diverges as $x\to0^+$, whereas
$h^+$ itself tends to $0$. Like the logistic expansion in $\lambda$, it has no
term of second order in $n$. Inserted into~\eqref{eq:ode_0}, it gives
$\dot x=\kappa\bigl[\tfrac12+\tfrac{n}{4}\ln(x/\theta)\bigr]-\gamma x$, which
is linear neither in $x$ nor in $\ln x$, because degradation is linear in $x$;
the logistic expansion gives an affine equation in $x$.
For $n>1$ the Hill function also has no quadratic term at its inflection
point $x_c=\theta\bigl((n-1)/(n+1)\bigr)^{1/n}<\theta$, but there its value is
$(n-1)/(2n)$ instead of $\tfrac12$ and its slope,
$(n^2-1)/(4nx_c)$, is not proportional to $n$. What is specific to the logistic
function is that its half-maximal point, where the threshold sits, is also its
inflection point, for every $\lambda$: the cubic residual holds at the
threshold itself, with slope $\lambda/4=n/(4\theta)$, and in concentration
coordinates, in which the degradation term of~\eqref{eq:ode_0} is linear.
\end{remark}

\subsection{Compound regulatory functions}
\label{sec:compound_error}

Regulatory functions built from several regulators are products (AND) and
De~Morgan combinations (OR) of logistic factors
(Appendix~\ref{app:boolean_logistic}).

\begin{proposition}[AND product]
\label{prop:and_error}
Let $\Phi_{\mathrm{AND}}=\prod_{l=1}^{m}f(s_l;\lambda_l)$, where each factor is
an activation or a repression with signed deviation $s_l$, and let
$a_l=\lambda_l s_l$ and $\bar S=\max_l|a_l|\le2$. Then
\begin{equation}
  \Phi_{\mathrm{AND}}=2^{-m}+\frac{2^{1-m}}{4}\sum_{l=1}^{m}a_l+R_m,
  \label{eq:and_first_order}
\end{equation}
with
\begin{equation}
  \begin{aligned}
  |R_m|&\le2^{-m}\Bigl[\Bigl(1+\tfrac{\bar S}{2}\Bigr)^{m}-1-\tfrac{m\bar S}{2}\Bigr]
  +\frac{m\,\bar S^3}{48}\\
  &=2^{-m}\,\frac{m(m-1)}{8}\,\bar S^2+O(\bar S^3).
  \end{aligned}
  \label{eq:and_error}
\end{equation}
\end{proposition}

\begin{proof}
Write $f_l=\ell_l+e_l$ with $\ell_l=\tfrac12+\tfrac{a_l}{4}$ and
$|e_l|\le|a_l|^3/48$ (Proposition~\ref{prop:error_bound}). The hypothesis
$\bar S\le2$ gives $\ell_l\in[0,1]$, and $f_l\in(0,1)$. The telescoping
identity
$\prod_l f_l-\prod_l\ell_l=\sum_l e_l\prod_{j<l}f_j\prod_{j>l}\ell_j$ then
yields $|\prod_l f_l-\prod_l\ell_l|\le\sum_l|e_l|\le m\bar S^3/48$. Next,
$\prod_l\ell_l=2^{-m}\prod_l(1+a_l/2)=2^{-m}\sum_{k=0}^{m}e_k(\mathbf{a})2^{-k}$,
where $e_k$ is the $k$-th elementary symmetric polynomial and
$|e_k(\mathbf{a})|\le\binom{m}{k}\bar S^k$. The terms $k=0,1$ give the affine
part of~\eqref{eq:and_first_order}, and the terms $k\ge2$ are bounded by
$2^{-m}\sum_{k\ge2}\binom{m}{k}(\bar S/2)^k$, which is the first term
of~\eqref{eq:and_error}. The triangle inequality concludes.
\end{proof}

\begin{remark}[Order hierarchy]
\label{rem:compound_order}
A single factor is accurate to third order. For $m\ge2$ factors the pairwise
products $a_la_{l'}$ make the affine approximation second-order accurate;
the quadratic term vanishes only for $m=1$. Third-order accuracy is recovered
by keeping the pairwise terms,
\begin{equation}
  \begin{aligned}
  \Phi_{\mathrm{AND}}={}&2^{-m}+\frac{2^{1-m}}{4}\sum_l a_l\\
  &+2^{-m}\sum_{l<l'}\frac{a_la_{l'}}{4}+O(\bar S^3),
  \end{aligned}
  \label{eq:and_second_order}
\end{equation}
at the price of quadratic (state-product) terms in the vector field.
\end{remark}

\begin{proposition}[De~Morgan OR]
\label{prop:or_approx}
For $\Phi_{\mathrm{OR}}=1-\prod_{k=1}^{m}f^-(x_k;\theta_k,\lambda_k)$, the OR
of $m$ activating literals,
\begin{equation}
  \Phi_{\mathrm{OR}}=\bigl(1-2^{-m}\bigr)+\frac{2^{1-m}}{4}\sum_{k=1}^{m}\lambda_k(x_k-\theta_k)+R'_m,
  \label{eq:or_first_order}
\end{equation}
where $|R'_m|$ obeys the bound~\eqref{eq:and_error} with
$\bar S=\max_k\lambda_k|x_k-\theta_k|\le2$.
\end{proposition}

\begin{proof}
Apply Proposition~\ref{prop:and_error} to $\prod_kf^-(x_k)$, whose signed
deviations are $s_k=\theta_k-x_k$, and subtract from $1$.
\end{proof}

\begin{remark}[Values at threshold and basal expression]
\label{rem:basal_topology}
When all regulators sit at their thresholds, an AND of $m$ literals takes the
value $2^{-m}$ and an OR of $m$ literals the value $1-2^{-m}$. These are not
the minimal production levels: since every factor is positive, the production
of a gene regulated by an AND is bounded below by the product of its factors
at the extreme admissible concentrations (for an activator,
$f^+(0)=1/(1+e^{n})$ under slope matching), which is positive but can be very
small. With Hill activation, by contrast, $h^+(0)=0$, so the all-off state of
a positive feedback loop is an equilibrium; with logistic activation it is
not. This shutdown-prevention property and its biological interpretation are
discussed in Ref.~\onlinecite{belgacem2026mbs}; a leaky Hill model has the same
qualitative feature. The floor is a modeling choice, not an advantage in
itself. Under slope matching it is fixed by $n$,
$f^+(0)=1/(1+e^{n})$; for a tightly silenced promoter with a small $n$,
keeping $f^+(0)$ below the measured basal level requires $\lambda\theta>n$, at
the cost of the slope match at $\theta$.
\end{remark}

\section{Affine reduction of logistic GRNs}
\label{sec:linearization}

\subsection{Disjunctive normal form}
\label{subsec:dnf}

Consider model~\eqref{eq:ode_0} with each $\Phi_i$ the logistic image of a
Boolean rule in disjunctive normal form (Appendix~\ref{app:boolean_logistic}),
$\varphi_i=C_{i,1}\vee\cdots\vee C_{i,M_i}$, where each clause $C_{i,k}$ is a
conjunction of $m_{i,k}$ literals, each regulator appears at most once in a
clause, and regulator $j$ acts on gene $i$ with a single threshold
$\theta_{ij}$ and steepness $\lambda_{ij}=n_{ij}/\theta_{ij}$. The clause image
is $\Phi_{i,k}=\prod_{l\in C_{i,k}}f_l^{\pm}$ and
$\Phi_i=1-\prod_{k}(1-\Phi_{i,k})$.

\begin{theorem}[DNF linearization]
\label{thm:dnf_linear}
Let $p_{i,k}=2^{-m_{i,k}}$ be the value of clause $C_{i,k}$ when all its
regulators sit at their thresholds, $w_{i,k}=\prod_{l\ne k}(1-p_{i,l})$ its
clause weight, and $\phi_i^0=1-\prod_{k=1}^{M_i}(1-p_{i,k})$. Let
$\boldsymbol{\theta}_i\in\mathbb{R}^N$ have $j$-th component $\theta_{ij}$
if $j$ regulates $i$ and $0$ otherwise. Then
\begin{equation}
  \Phi_i(\mathbf{x})=\phi_i^0+\boldsymbol{\Gamma}_i^{\top}(\mathbf{x}-\boldsymbol{\theta}_i)
  +O(\bar S^2),
  \label{eq:dnf_affine}
\end{equation}
with sensitivity vector
\begin{equation}
  (\Gamma_i)_j=\sum_{k:\,j\in C_{i,k}}w_{i,k}\,\sigma_{ijk}\,\frac{\lambda_{ij}\,2^{1-m_{i,k}}}{4},
  \label{eq:dnf_sensitivity}
\end{equation}
where $\sigma_{ijk}=+1$ for an activating and $-1$ for a repressing literal,
and $\bar S=\max_{j}\lambda_{ij}|x_j-\theta_{ij}|$.
\end{theorem}

\begin{proof}
By Proposition~\ref{prop:and_error}, each clause satisfies
$\Phi_{i,k}=p_{i,k}+\mathbf{q}_{i,k}^{\top}(\mathbf{x}-\boldsymbol{\theta}_i)+O(\bar S^2)$
with $(\mathbf{q}_{i,k})_j=\sigma_{ijk}\lambda_{ij}2^{1-m_{i,k}}/4$ for
$j\in C_{i,k}$ and $0$ otherwise. Expanding
$\prod_k(1-\Phi_{i,k})$ to first order,
\begin{equation*}
  \prod_k(1-\Phi_{i,k})=(1-\phi_i^0)-\sum_k w_{i,k}\,\mathbf{q}_{i,k}^{\top}(\mathbf{x}-\boldsymbol{\theta}_i)+O(\bar S^2),
\end{equation*}
and subtracting from $1$ gives~\eqref{eq:dnf_affine}--\eqref{eq:dnf_sensitivity}.
\end{proof}

For a pure AND of $m_i$ regulators ($M_i=1$), Theorem~\ref{thm:dnf_linear}
reduces to~\eqref{eq:and_first_order}:
\begin{equation}
  \begin{aligned}
  \Phi_i\approx{}&2^{-m_i}+\frac{2^{1-m_i}}{4}\Bigl[\sum_{j\in\mathcal{A}_i}\lambda_{ij}(x_j-\theta_{ij})\\
  &-\sum_{k\in\mathcal{R}_i}\lambda_{ik}(x_k-\theta_{ik})\Bigr],
  \end{aligned}
  \label{eq:fi_approx_general}
\end{equation}
with activators $\mathcal{A}_i$, repressors $\mathcal{R}_i$ and the remainder
bound of Proposition~\ref{prop:and_error}.

\subsection{The affine system}
\label{subsec:affine_system}

\begin{theorem}[Affine GRN]
\label{thm:affine_grn}
Under the assumptions of Theorem~\ref{thm:dnf_linear}, model~\eqref{eq:ode_0}
satisfies $\dot{\mathbf{x}}=A\mathbf{x}+\mathbf{b}+\boldsymbol{\varepsilon}(\mathbf{x})$ with
\begin{align}
  A_{ij}&=\kappa_i\,(\Gamma_i)_j-\gamma_i\,\delta_{ij},
  \label{eq:general_A}\\
  b_i&=\kappa_i\bigl[\phi_i^0-\boldsymbol{\Gamma}_i^{\top}\boldsymbol{\theta}_i\bigr]
  \nonumber\\
     &=\kappa_i\phi_i^0-\sum_{j=1}^{N}\bigl(A_{ij}+\gamma_i\delta_{ij}\bigr)\theta_{ij},
  \label{eq:general_b}
\end{align}
where $\delta_{ij}$ is the Kronecker delta and
$\varepsilon_i(\mathbf{x})=\kappa_i[\Phi_i(\mathbf{x})-\phi_i^0-\boldsymbol{\Gamma}_i^{\top}(\mathbf{x}-\boldsymbol{\theta}_i)]=O(\bar S^2)$.
If $\Phi_i$ is a single literal ($M_i=m_{i,1}=1$) with regulator $j(i)$, the
remainder is given exactly by Proposition~\ref{prop:error_bound}:
$|\varepsilon_i(\mathbf{x})|=\kappa_i\,g\bigl(\lambda_{ij(i)}|x_{j(i)}-\theta_{ij(i)}|\bigr)\le\kappa_i|\lambda_{ij(i)}(x_{j(i)}-\theta_{ij(i)})|^3/48$.
\end{theorem}

\begin{proof}
Substitute~\eqref{eq:dnf_affine} in~\eqref{eq:ode_0} and collect the
coefficients of $\mathbf{x}$ and the constant terms.
\end{proof}

\begin{remark}[The threshold shift in $\mathbf{b}$]
\label{rem:b_correction}
Because the expansion is centered at the thresholds, not at $\mathbf{x}=\mathbf{0}$,
$\mathbf{b}$ differs from $(\kappa_i\phi_i^0)_i$ whenever a regulator has a
non-zero threshold. For the two-gene oscillator of
Sec.~\ref{subsec:stricker},~\eqref{eq:general_b} gives
$b_1=\kappa_1/2+\kappa_1\lambda_2\theta_2/4=0.36$ and
$b_2=\kappa_2/2-\kappa_2\lambda_1\theta_1/4=0$, in agreement with the direct
expansion~\eqref{eq:oscillator_linear}, whereas $(\kappa_i\phi_i^0)_i=(0.18,0.18)$.
\end{remark}

\begin{remark}[Structure of $A$]
\label{rem:A_structure}
(i)~For $j\ne i$, the sign of $A_{ij}$ is the sign of the net action of gene
$j$ on gene $i$, so $A+\diag(\gamma_i)$ is a weighted signed adjacency matrix of
the regulatory graph. (ii)~By the Gershgorin theorem, the affine system is
stable if $A_{ii}+\sum_{j\ne i}|A_{ij}|<0$ for every $i$; without
self-regulation this reads $\sum_{j\ne i}|A_{ij}|<\gamma_i$.
(iii)~The weight $w_{i,k}\in(0,1)$ is smaller when the competing clauses have
larger values at threshold (fewer literals): a gene with several active
pathways is less sensitive to any single one.
\end{remark}

\subsection{Equilibrium error}
\label{subsec:eq_error}

\begin{proposition}[Equilibrium error identity]
\label{prop:eq_error}
Let $\mathbf{x}^*$ be an equilibrium of~\eqref{eq:ode_0}, let $A$ be invertible
and let $\hat{\mathbf{x}}=-A^{-1}\mathbf{b}$ be the equilibrium of the affine
system. Then
\begin{equation}
  \begin{gathered}
  \mathbf{x}^*-\hat{\mathbf{x}}=-A^{-1}\boldsymbol{\varepsilon}(\mathbf{x}^*),\\
  \|\mathbf{x}^*-\hat{\mathbf{x}}\|\le\|A^{-1}\|\,\|\boldsymbol{\varepsilon}(\mathbf{x}^*)\|.
  \end{gathered}
  \label{eq:eq_error}
\end{equation}
\end{proposition}

\begin{proof}
$\mathbf{0}=A\mathbf{x}^*+\mathbf{b}+\boldsymbol{\varepsilon}(\mathbf{x}^*)$ and
$\mathbf{0}=A\hat{\mathbf{x}}+\mathbf{b}$.
\end{proof}

Together with Theorem~\ref{thm:affine_grn}, identity~\eqref{eq:eq_error}
attributes the equilibrium error to the individual regulations through
$\lambda_{ij}|x^*_j-\theta_{ij}|$, and turns into an a priori bound whenever a
region containing $\mathbf{x}^*$ is known.

\section{Benchmark motifs}
\label{sec:benchmarks}

\subsection{Single-gene auto-repressor}
\label{subsec:autorep}

For $\dot x=\kappa f^-(x;\theta,\lambda)-\gamma x$, production decreases and
degradation increases with $x$, so there is a unique equilibrium $x^*$, which
is globally asymptotically stable. The affine surrogate
$\dot x=\kappa\bigl[\tfrac12-\tfrac{\lambda}{4}(x-\theta)\bigr]-\gamma x$ gives
\begin{equation}
  \hat x=\frac{\kappa(2+\lambda\theta)}{4\gamma+\kappa\lambda},
  \qquad
  \mu=-\Bigl(\gamma+\frac{\kappa\lambda}{4}\Bigr),
  \label{eq:autorep}
\end{equation}
while the exact eigenvalue is $-(\gamma+\kappa\lambda f^-(1-f^-))$ at $x^*$.
Proposition~\ref{prop:eq_error} reads
$(\gamma+\kappa\lambda/4)(x^*-\hat x)=\kappa\,[f^-(x^*)-\tfrac12+\tfrac{\lambda}{4}(x^*-\theta)]$,
hence
$|x^*-\hat x|=\kappa\,g(\lambda|x^*-\theta|)/(\gamma+\kappa\lambda/4)\le\kappa|\lambda(x^*-\theta)|^3/(48\gamma+12\kappa\lambda)$.
For $\kappa=1$, $\gamma=0.5$, $\theta=1.5$ and $\lambda=2$ ($n=3$),
$\hat x=1.25$ and $x^*=1.2474$; the error $0.0026$ is within $3\%$ of the cubic
bound $0.0027$, since $\lambda|x^*-\theta|=0.51$ lies well inside the window
of Remark~\ref{rem:window}. The eigenvalues are $-1$ (surrogate) and $-0.969$
(exact).

\subsection{Two-gene activator--repressor oscillator}
\label{subsec:stricker}

The dual-feedback oscillator of Stricker et al.~\cite{stricker2008fast}
combines positive autoregulation of the activator AraC with negative feedback
through the repressor LacI, and a delay in the negative loop is essential to
its sustained oscillations~\cite{stricker2008fast,joshi2020tunability}. We
use the delay-free caricature that keeps only the cross-regulations,
\begin{equation}
  \begin{aligned}
  \dot x_1&=\kappa_1\,f^-(x_2;\theta_2,\lambda_2)-\gamma_1x_1,\\
  \dot x_2&=\kappa_2\,f^+(x_1;\theta_1,\lambda_1)-\gamma_2x_2,
  \end{aligned}
  \label{eq:oscillator_x1_x2}
\end{equation}
\begin{figure}[t]
  \centering
  \includegraphics[width=\columnwidth]{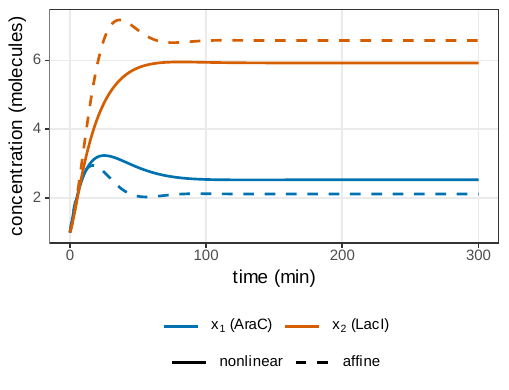}
  \caption{Two-gene caricature~\eqref{eq:oscillator_x1_x2} with the parameters
    of Table~\ref{tab:parameters}, from $x_1(0)=x_2(0)=1$. Solid: nonlinear
    model; dashed: affine model~\eqref{eq:oscillator_linear}. The steady-state
    offsets are explained by Proposition~\ref{prop:eq_error}.}
  \label{fig:logistic_compare}
\end{figure}

in which $x_1$ (activator) activates gene~2 and $x_2$ (repressor) represses
gene~1. The divergence of~\eqref{eq:oscillator_x1_x2} is
$-\gamma_1-\gamma_2<0$, so by Bendixson's criterion the model has no periodic
orbit for any parameter values; its nullclines meet once and, by the
Poincar\'e--Bendixson theorem in the invariant box
$[0,\kappa_1/\gamma_1]\times[0,\kappa_2/\gamma_2]$, the unique equilibrium is
globally asymptotically stable. The model is a test bed for the reduction,
not a model of sustained oscillations.

Applying~\eqref{eq:logistic_full_taylor} to both factors gives
$\dot{\mathbf{x}}\approx A\mathbf{x}+\mathbf{b}$ with
\begin{equation}
  A=\begin{bmatrix}-\gamma_1&-\dfrac{\kappa_1\lambda_2}{4}\\[6pt]\dfrac{\kappa_2\lambda_1}{4}&-\gamma_2\end{bmatrix},\quad
  \mathbf{b}=\begin{bmatrix}\dfrac{\kappa_1}{2}+\dfrac{\kappa_1\lambda_2\theta_2}{4}\\[6pt]\dfrac{\kappa_2}{2}-\dfrac{\kappa_2\lambda_1\theta_1}{4}\end{bmatrix},
  \label{eq:oscillator_linear}
\end{equation}
$\operatorname{tr}A=-(\gamma_1+\gamma_2)<0$ and
$\det A=\gamma_1\gamma_2+\kappa_1\kappa_2\lambda_1\lambda_2/16>0$, so the
affine system is always stable, with a unique equilibrium
\begin{equation}
  \hat{\mathbf{x}}=\frac{1}{\det A}
  \begin{bmatrix}\gamma_2b_1-\tfrac{\kappa_1\lambda_2}{4}b_2\\[4pt]\tfrac{\kappa_2\lambda_1}{4}b_1+\gamma_1b_2\end{bmatrix}.
  \label{eq:equilibrium_approx}
\end{equation}
The equilibrium is a focus if $(\gamma_1-\gamma_2)^2<\kappa_1\kappa_2\lambda_1\lambda_2/4$
and a node otherwise. When $\lambda_1\theta_1=2$, i.e.\ $n_1=2$, the constant
$b_2$ vanishes exactly.

\begin{table}[t]
\caption{Illustrative parameters of the two-gene caricature~\eqref{eq:oscillator_x1_x2}.
  They are not fitted to data; the degradation rate corresponds to a
  half-life of about $12$~min.}
\label{tab:parameters}
\begin{ruledtabular}
\begin{tabular}{lll}
Parameter & Value & Meaning\\
\colrule
$\kappa_1=\kappa_2$ & $0.36$ molecules min$^{-1}$ & maximal production\\
$\gamma_1=\gamma_2$ & $0.058$ min$^{-1}$ & degradation\\
$\theta_1$, $\theta_2$ & $1$, $5$ molecules & thresholds\\
$n_1=n_2$ & $2$ & Hill coefficients\\
$\lambda_1$, $\lambda_2$ & $2$, $0.4$ molecule$^{-1}$ & $\lambda_j=n_j/\theta_j$\\
\end{tabular}
\end{ruledtabular}
\end{table}

With the values of Table~\ref{tab:parameters},
\begin{equation}
  A=\begin{bmatrix}-0.058&-0.036\\0.18&-0.058\end{bmatrix},\qquad
  \mathbf{b}=\begin{bmatrix}0.36\\0\end{bmatrix},
  \label{eq:stricker_numeric}
\end{equation}
$\det A=0.009844$ and $\hat{\mathbf{x}}=(2.121,\,6.583)$ molecules, while the
nonlinear model has $\mathbf{x}^*=(2.533,\,5.930)$; the relative errors are
$16.2\%$ and $11.0\%$ (Fig.~\ref{fig:logistic_compare}).
Proposition~\ref{prop:eq_error} explains them. At $\mathbf{x}^*$ the
repression factor has $\lambda_2|x_2^*-\theta_2|=0.37$, well inside the window
of Remark~\ref{rem:window}, but the activation factor has
$\lambda_1|x_1^*-\theta_1|=3.07$, far outside it. The exact factor error is
$g(3.07)=0.311$ (the cubic envelope would give $0.600$), so
$\boldsymbol{\varepsilon}(\mathbf{x}^*)=(0.0004,\,-0.1119)$, and
$-A^{-1}\boldsymbol{\varepsilon}(\mathbf{x}^*)=(0.412,\,-0.652)$ reproduces
$\mathbf{x}^*-\hat{\mathbf{x}}$ to all printed digits. The same mechanism
affects the dynamics: $A$ has eigenvalues $-0.058\pm0.0805i$, whereas the
Jacobian of the nonlinear model at $\mathbf{x}^*$ has $-0.058\pm0.0327i$,
because the slope of the saturated activation,
$\lambda_1f^+(1-f^+)=0.086$, is much smaller than $\lambda_1/4=0.5$. Both
predict a stable focus. The reduction is accurate when the operating point
lies in the window of Remark~\ref{rem:window}; when a regulator is strongly
saturated, the expansion should be centered at the operating point instead.

\subsection{Self-inhibitory, mutually activating pair}
\label{subsec:vinoth}

Vinoth et al.~\cite{vinoth2025extreme} studied two self-inhibitory, mutually
activating genes with transcriptional delays, modeled with Hill functions. We
consider a delay-free logistic version,
\begin{equation}
  \begin{aligned}
  \dot A&=(g_A+g_{AB}B)\,f^-(A;A_0,\lambda)-k_AA,\\
  \dot B&=(g_B+g_{BA}A)\,f^-(B;B_0,\lambda)-k_BB,
  \end{aligned}
  \label{eq:vinoth}
\end{equation}
with $g_A=g_B=50$~nM\,min$^{-1}$, $k_A=0.20$ and $k_B=0.24$~min$^{-1}$ as in
Ref.~\onlinecite{vinoth2025extreme}, and $g_{AB}=g_{BA}=2.5$~min$^{-1}$,
$A_0=B_0=70$~nM and $\lambda=n/A_0=4/70\approx0.057$~nM$^{-1}$ ($n=4$) chosen
for illustration. Replacing only the self-inhibition factors by
$\tfrac12-\tfrac{\lambda}{4}(A-A_0)$ and $\tfrac12-\tfrac{\lambda}{4}(B-B_0)$
gives a bilinear, not affine, surrogate, since the production prefactors
$g_A+g_{AB}B$ and $g_B+g_{BA}A$ are kept.

\begin{figure}[t]
  \centering
  \includegraphics[width=\columnwidth]{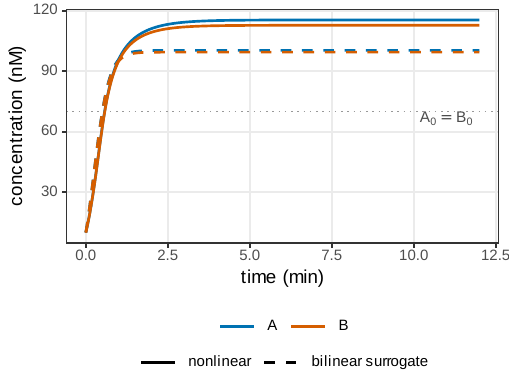}
  \caption{Delay-free pair~\eqref{eq:vinoth} from $A(0)=B(0)=10$~nM. Solid:
    nonlinear model; dashed: surrogate with affine self-inhibition. The
    steady state lies at $\lambda(A^*-A_0)=2.59$, outside the validity window,
    which explains the $13\%$ offset.}
  \label{fig:vinoth}
\end{figure}

In the nonlinear model, $A$ and $B$ settle at
$(A^*,B^*)=(115.4,\,112.8)$~nM; in the surrogate, at $(100.3,\,99.4)$~nM, i.e.\
$13.1\%$ and $11.8\%$ lower
(Fig.~\ref{fig:vinoth}). At the nonlinear equilibrium
$\lambda(A^*-A_0)=2.59$: the affine factor would be $-0.148$, a negative
production, whereas the true factor is $0.070$, the exact factor error being
$g(2.59)=0.218$. The surrogate equilibrium itself has $\lambda(A-A_0)=1.73$,
also outside the window. The transient is fast and leaves the window early:
$A(t)$ spends only $0.57$~min with $\lambda|A-A_0|\le1.34$, and the surrogate
reaches $95\%$ of its final value in $0.98$~min against $1.79$~min for the
nonlinear model. This motif therefore marks the limit of the threshold-centered
reduction: strong self-inhibition holds the steady state far above threshold,
where the affine factor is not valid. The delays of the original model, which
produce Hopf bifurcations and extreme events~\cite{vinoth2025extreme}, are
outside the scope of the present analysis.

\section{Bifurcations of cyclic repressilators}
\label{sec:ring}

\subsection{Circulant spectrum}
\label{subsec:multi_gene}

The symmetric $N$-gene cyclic repressilator, with indices modulo $N$, is
\begin{equation}
  \dot x_i=\kappa\,f^-(x_{i-1};\theta,\lambda)-\gamma x_i,\qquad i=1,\dots,N;
  \label{eq:ring}
\end{equation}
$N=3$ is the repressilator of Elowitz and Leibler~\cite{elowitz2000synthetic}.
Since production is decreasing, the symmetric equilibrium
$x_i=\bar x$, with $\gamma\bar x=\kappa f^-(\bar x)$, is unique among
symmetric states. The affine surrogate has the symmetric equilibrium
\begin{equation}
  \hat x=\frac{\kappa/2+\kappa\lambda\theta/4}{\gamma+\kappa\lambda/4},
  \label{eq:rep_eqm}
\end{equation}
and both equal $\theta$ exactly when
\begin{equation}
  \theta=\frac{\kappa}{2\gamma},
  \label{eq:alignment}
\end{equation}
i.e.\ when the threshold sits at half the maximal expression level. The
surrogate Jacobian is the circulant matrix
$A_{\mathrm{rep}}=-\gamma I-c\,P$, with $c=\kappa\lambda/4$ and $P$ the cyclic
shift ($P_{i,i-1}=1$); for $N=3$,
\begin{equation}
  A_{\mathrm{rep}}=\begin{bmatrix}-\gamma&0&-c\\-c&-\gamma&0\\0&-c&-\gamma\end{bmatrix}.
  \label{eq:repressilator_jacobian}
\end{equation}

\begin{proposition}[Spectrum and instabilities of the logistic ring]
\label{prop:ring}
The eigenvalues of $A_{\mathrm{rep}}$ are
\begin{equation}
  \mu_k=-\gamma-c\,e^{-2\pi ik/N},\qquad k=0,\dots,N-1,
  \label{eq:ring_eigs}
\end{equation}
with $\operatorname{Re}\mu_k=-\gamma-c\cos(2\pi k/N)$.
\begin{enumerate}[label=\textup{(\roman*)},leftmargin=*]
\item Mode $k$ is unstable if and only if $\cos(2\pi k/N)<0$ and
$\lambda>\lambda_k\coloneqq4\gamma/\bigl(\kappa|\cos(2\pi k/N)|\bigr)$.
\item For odd $N\ge3$, the first instability occurs at
\begin{equation}
  \lambda^*(N)=\frac{4\gamma}{\kappa\cos(\pi/N)}
  \label{eq:hopf_threshold}
\end{equation}
through the complex pair $k=(N\pm1)/2$, which crosses the imaginary axis
transversally, $d\operatorname{Re}\mu_k/d\lambda=\tfrac{\kappa}{4}\cos(\pi/N)>0$,
at the frequency
\begin{equation}
  \omega_{\mathrm{osc}}(N)=\gamma\tan(\pi/N).
  \label{eq:hopf_freq}
\end{equation}
\item For even $N$, the first instability occurs at $\lambda=4\gamma/\kappa$
through the real eigenvalue $\mu_{N/2}=-\gamma+c$.
\end{enumerate}
\end{proposition}

\begin{proof}
$P$ has eigenvalues $e^{-2\pi ik/N}$ with Fourier eigenvectors, which
gives~\eqref{eq:ring_eigs}; (i) follows. For odd $N$, the most negative cosine
is $\cos(\pi(N\mp1)/N)=-\cos(\pi/N)$, giving~\eqref{eq:hopf_threshold}; at
this threshold
$|\operatorname{Im}\mu_k|=c\sin(\pi/N)=\gamma\sin(\pi/N)/\cos(\pi/N)$, which
is~\eqref{eq:hopf_freq}. For even $N$, $\cos(\pi)=-1$ and
$\operatorname{Im}\mu_{N/2}=c\sin\pi=0$.
\end{proof}

Proposition~\ref{prop:ring} is the secant
condition~\cite{tyson1978dynamics,thron1991secant} for a loop of $N$ identical
first-order stages with gain $c/\gamma$: the loop is stable as long as
$(c/\gamma)^N<\sec^N(\pi/N)$, and the frequency at the boundary is the
phase-crossover frequency of $N$ identical lags $1/(s+\gamma)$, at which each
stage contributes a phase $\pi/N$. Neither the threshold nor the frequency is
specific to the logistic function. What the logistic parametrization adds is
the explicit loop gain $c=\kappa\lambda/4$ and the following exactness
property.

\begin{corollary}[Exactness for the nonlinear ring]
\label{cor:ring_exact}
Under~\eqref{eq:alignment}, $\mathbf{x}^*=\theta\mathbf{1}$ is an equilibrium
of the nonlinear ring~\eqref{eq:ring} and its Jacobian equals
$A_{\mathrm{rep}}$, because $df^-/dx=-\lambda/4$ at $x=\theta$.
Proposition~\ref{prop:ring} then describes exact eigenvalue crossings of the
nonlinear ring. For odd $N$, the equilibrium loses stability at
$\lambda^*(N)$ through a Hopf bifurcation; for even $N$, it
loses stability at $\lambda=4\gamma/\kappa$ through a supercritical pitchfork
of the alternating mode, on which the rotation $x_i\mapsto x_{i+1}$ of the
ring acts as $-1$.
Without~\eqref{eq:alignment}, the exact threshold for odd $N$ solves
$\kappa\lambda\bar f(1-\bar f)\cos(\pi/N)=\gamma$ with
$\bar f=\gamma\bar x/\kappa$, and the frequency at the threshold is still
$\gamma\tan(\pi/N)$.
\end{corollary}

\begin{proof}[Proof of criticality for even $N$]
Under~\eqref{eq:alignment} the vector field is odd about $\mathbf{x}^*$, since
$f^-(\theta+y)-\tfrac12$ is odd in $y$, and the third derivative of $f^-$ at
$\theta$ equals $\lambda^3/8$ by~\eqref{eq:logistic_full_taylor}. Projecting
onto the alternating mode $\mathbf{v}=N^{-1/2}(1,-1,\dots,-1)$ gives the
reduced equation $\dot y=(\kappa\lambda/4-\gamma)\,y-\kappa\lambda^3y^3/(48N)+O(y^5)$,
whose cubic coefficient is negative.
\end{proof}

For odd $N$ the direction of the Hopf bifurcation is set by its first
Lyapunov coefficient, for which Page and
Perez-Carrasco~\cite{page2018degradation} give a general formula for
repressive rings; we do not evaluate it here. The simulations of
Sec.~\ref{subsec:ring_numerics} show stable limit cycles whose squared
amplitude grows linearly with $\lambda-\lambda^*$, as expected for a
supercritical bifurcation.

Away from~\eqref{eq:alignment} the surrogate threshold can be far from the
exact one: for $N=3$, $\kappa=1$ and $\gamma=0.5$, the surrogate gives
$\lambda^*=4$ for every $\theta$, whereas the exact threshold is $4.53$ for
$\theta=0.5$ and $11.3$ for $\theta=2$.

In terms of $n=\lambda\theta$, alignment~\eqref{eq:alignment} gives the
threshold $n^*=2/\cos(\pi/N)$, i.e.\ $4$ for $N=3$ and $2.47$ for $N=5$.

\subsection{Numerical confirmation}
\label{subsec:ring_numerics}

\begin{figure*}[t]
  \centering
  \includegraphics[width=\textwidth]{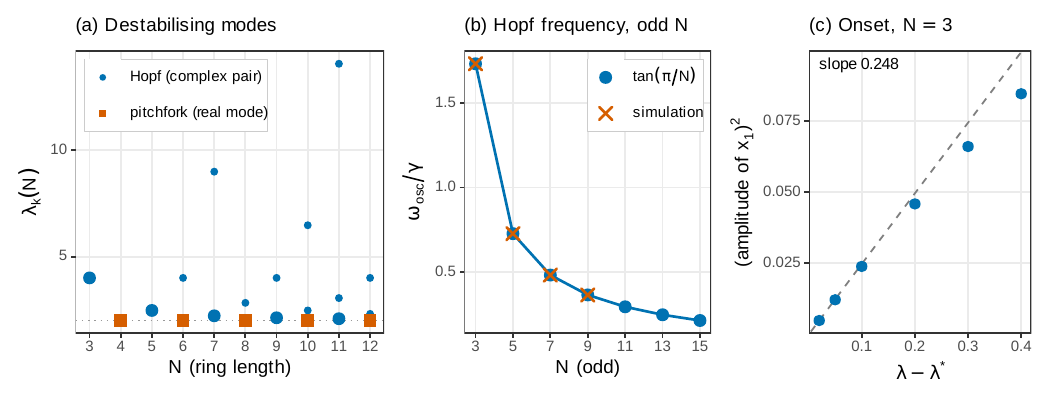}
  \caption{Cyclic logistic repressilator~\eqref{eq:ring} with $\kappa=1$,
    $\gamma=0.5$, $\theta=\kappa/(2\gamma)=1$.
    (a)~Critical steepness $\lambda_k(N)$ of every destabilizing mode;
    large symbols mark the first instability (Hopf for odd $N$, pitchfork for
    even $N$), the dotted line is $4\gamma/\kappa$.
    (b)~Frequency at the Hopf threshold, $\omega_{\mathrm{osc}}/\gamma=\tan(\pi/N)$,
    Eq.~\eqref{eq:hopf_freq}, and frequencies of the simulated limit cycles
    ($\times$) at $\lambda=1.02\lambda^*(N)$.
    (c)~Squared amplitude of $x_1$ on the limit cycle for $N=3$ versus
    $\lambda-\lambda^*$; the dashed line has the slope measured at
    $\lambda-\lambda^*=0.02$.}
  \label{fig:bifurcation_cascade}
\end{figure*}

Figure~\ref{fig:bifurcation_cascade} confirms Proposition~\ref{prop:ring} and
Corollary~\ref{cor:ring_exact} on the nonlinear ring with $\kappa=1$,
$\gamma=0.5$, $\theta=1$, which satisfies~\eqref{eq:alignment}. At
$\lambda=1.02\lambda^*(N)$ the simulated limit cycles have
$\omega/\gamma=1.7322$, $0.7267$, $0.4817$ and $0.3642$ for $N=3,5,7,9$,
against $\tan(\pi/N)=1.7321$, $0.7265$, $0.4816$ and $0.3640$; at
$\lambda=0.99\lambda^*(N)$ the oscillations decay. For $N=3$ the squared
amplitude of $x_1$ grows linearly with $\lambda-\lambda^*$, with ratio $0.248$
at $\lambda-\lambda^*=0.02$. For $N=4$ and $N=6$ at $\lambda=2.2>4\gamma/\kappa$,
trajectories converge to the alternating equilibria with
$x_i\in\{0.497,\,1.503\}$ created by the pitchfork.

\begin{remark}[Cascade of mode crossings]
\label{rem:cascade}
Each mode with $\cos(2\pi k/N)<0$, i.e.\ $N/4<k<3N/4$, crosses at its own
$\lambda_k$, in the order of decreasing $|\cos(2\pi k/N)|$. For $N=4$ only
the pitchfork occurs, since modes $k=1,3$ have $\cos=0$. For $N=6$, the
pitchfork at $4\gamma/\kappa$ ($k=3$) is followed by a Hopf crossing of
$k=2,4$ at $8\gamma/\kappa$; for $N=8$, by a Hopf crossing of $k=3,5$ at
$4\sqrt2\,\gamma/\kappa\approx5.66\,\gamma/\kappa$. For odd $N$ all crossings
involve complex pairs (Fig.~\ref{fig:bifurcation_cascade}a). Crossings after
the first one occur at an already unstable equilibrium and create unstable
invariant sets; they do not change the attractor directly.
\end{remark}

\section{Feedback design on the affine model}
\label{sec:control}

\subsection{Controlled oscillator and its input matrix}
\label{subsec:controlled}

As in Refs.~\onlinecite{belgacem2020control,chambon2020qualitative}, inputs
$u_1,u_2\ge0$ scale the production terms, for instance through inducible
promoters:
\begin{equation}
  \begin{aligned}
  \dot x_1&=\kappa_1u_1\,f^-(x_2;\theta_2,\lambda_2)-\gamma_1x_1,\\
  \dot x_2&=\kappa_2u_2\,f^+(x_1;\theta_1,\lambda_1)-\gamma_2x_2.
  \end{aligned}
  \label{eq:controlled_oscillator}
\end{equation}
Replacing each factor by its affine surrogate $\ell_i$ gives
$\dot x_i=\kappa_iu_i\ell_i(\mathbf{x})-\gamma_ix_i$, which is bilinear in
$(\mathbf{x},\mathbf{u})$: the matrix $A(\mathbf{u})$ has off-diagonal entries
$-\kappa_1\lambda_2u_1/4$ and $\kappa_2\lambda_1u_2/4$. For design around a
nominal input $\mathbf{u}^*$ and its equilibrium $\mathbf{x}^*$, the deviations
$\xt=\mathbf{x}-\mathbf{x}^*$, $\delta\mathbf{u}=\mathbf{u}-\mathbf{u}^*$ obey
\begin{equation}
  \begin{gathered}
  \dot{\xt}=A\,\xt+B\,\delta\mathbf{u}+\text{h.o.t.},\\
  A=A(\mathbf{u}^*),\qquad
  B=\diag\bigl(\kappa_i\,f_i(\mathbf{x}^*)\bigr),
  \end{gathered}
  \label{eq:design_model}
\end{equation}
where $f_i$ is the logistic factor of gene $i$. The input matrix $B$ is the
Jacobian $\partial\dot{\mathbf{x}}/\partial\mathbf{u}$ of the plant; its
entries are positive, as increasing an inducer increases production. When the
regulators sit at their thresholds, $f_i(\mathbf{x}^*)=\ell_i(\mathbf{x}^*)=\tfrac12$
and the affine model gives the same $B$.

\begin{remark}[An input matrix to avoid]
\label{rem:B_distinction}
The coefficient of $u_i$ in the constant part of the surrogate,
$\kappa_1(2+\lambda_2\theta_2)/4$ and $\kappa_2(2-\lambda_1\theta_1)/4$, is the
surrogate extrapolated to $\mathbf{x}=\mathbf{0}$; it is not an input matrix,
can be negative (it equals $-0.25$ for the second gene below) and vanishes for
$\lambda_1\theta_1=2$. A gain computed from it places the poles of the wrong
matrix: with the parameters below, the gain
$K=B_{\mathrm{bil}}^{-1}(A-A_c)=\bigl[\begin{smallmatrix}-0.5&0.875\\1&-6\end{smallmatrix}\bigr]$,
designed with
$B_{\mathrm{bil}}=\diag(1,-0.25)$ and the companion matrix
$A_c=\bigl[\begin{smallmatrix}0&-1.375\\1&-2\end{smallmatrix}\bigr]$ to place the
poles at $-1\pm0.612i$, yields the true closed-loop eigenvalues $2.41$ and
$-0.16$, a saddle, and the nonlinear closed loop does not converge: from
$\mathbf{x}_0=(0.3,1.8)$ it reaches $(15.9,\,0.0)$ at $t=30$.
\end{remark}

\begin{figure*}[t]
  \centering
  \includegraphics[width=\textwidth]{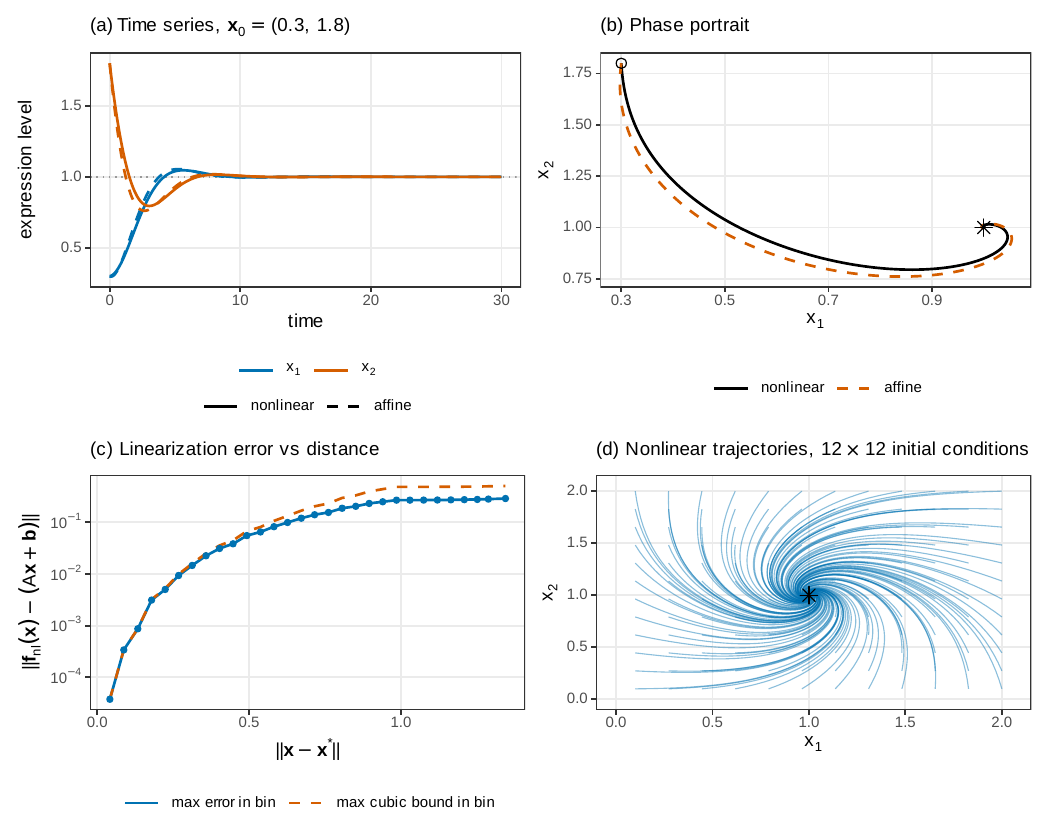}
  \caption{Oscillator~\eqref{eq:controlled_oscillator} with
    $\mathbf{u}=\mathbf{u}^*$ and the parameters of Table~\ref{tab:params}.
    (a,b)~Nonlinear (solid) and affine (dashed) trajectories from
    $\mathbf{x}_0=(0.3,1.8)$; $\circ$ initial condition, $\ast$ equilibrium.
    (c)~Maximum of
    $\|\mathbf{f}_{\mathrm{nl}}(\mathbf{x})-(A\mathbf{x}+\mathbf{b})\|$ over
    the points of a $60\times60$ grid of $[0.1,1.95]^2$ falling in each of
    $30$ distance bins, and maximum over the same points of the componentwise
    envelope
    $\bigl[\sum_i\kappa_i^2|\lambda_{j(i)}s_i|^6\bigr]^{1/2}/48$, where $j(i)$ is
    the regulator of gene $i$ and $s_i$ its signed deviation from threshold.
    (d)~Nonlinear trajectories from a $12\times12$ grid of initial conditions
    in $[0.1,2]^2$.}
  \label{fig:oscillator_full}
\end{figure*}

We use the nominal parameters of Table~\ref{tab:params}. They satisfy
$\kappa_i/2=\gamma_i\theta_i$, so $\mathbf{x}^*=(1,1)$ is an exact equilibrium
of both models, the affine model is exact at $\mathbf{x}^*$, and
\begin{equation}
  A=\begin{bmatrix}-0.5&-0.5\\0.75&-0.5\end{bmatrix},\qquad
  B=0.5\,I_2.
  \label{eq:numerical_AB}
\end{equation}
The eigenvalues of $A$ are $-0.5\pm0.612i$: a stable focus with frequency
$0.612$, period $10.26$ and damping ratio $0.632$. Figure~\ref{fig:oscillator_full}
compares the two models: from $\mathbf{x}_0=(0.3,1.8)$ the trajectories differ
by at most $0.096$, the linearization error stays below the componentwise cubic
envelope of Theorem~\ref{thm:affine_grn} at all $3600$ grid points (the ratio
reaches $0.9999$ near $\mathbf{x}^*$, as predicted by
Proposition~\ref{prop:error_bound}(iii)), and all $144$ sampled initial
conditions converge to $\mathbf{x}^*$.

\begin{table}[t]
\caption{Nominal parameters of the controlled oscillator~\eqref{eq:controlled_oscillator}
  (arbitrary units).}
\label{tab:params}
\begin{ruledtabular}
\begin{tabular}{lll}
Parameter & Value & Meaning\\
\colrule
$\kappa_1,\kappa_2$ & $1$ & maximal production\\
$\gamma_1,\gamma_2$ & $0.5$ & degradation\\
$\lambda_1$, $\lambda_2$ & $3$, $2$ & steepness of $x_1\!\to\!2$, $x_2\!\dashv\!1$\\
$\theta_1,\theta_2$ & $1$ & thresholds\\
$u_1^*,u_2^*$ & $1$ & nominal inputs\\
\end{tabular}
\end{ruledtabular}
\end{table}

\subsection{Controllability}
\label{subsec:controllability}

Since $B=0.5\,I_2$ is invertible, the pair $(A,B)$ is controllable, and
remains so for every $\mathbf{u}^*>0$ and every parameter set, because the
entries $\kappa_if_i(\mathbf{x}^*)$ are positive. For a general $N$-gene
affine network actuated at selected genes,
$\dot{\xt}=A\xt+B\,\delta\mathbf{u}$ with
$B=[\mathbf{e}_{j_1},\dots,\mathbf{e}_{j_{N_u}}]$, two classical tools apply.

\begin{theorem}[Lin~\cite{lin1974structural}]
\label{thm:lin}
A pair $(\bar A,\bar B)$ whose entries are fixed zeros or independent free
parameters is structurally controllable, i.e.\ controllable for almost all
values of the free parameters, if and only if every state node is reachable
from an input node in the associated digraph and the digraph has no dilation
(equivalently, it is spanned by a cactus).
\end{theorem}

\begin{corollary}[Structural controllability of GRNs]
\label{cor:structural_ctrl}
If the entries of $A$ in~\eqref{eq:general_A} are treated as independent
parameters, the network actuated at genes $j_1,\dots,j_{N_u}$ is structurally
controllable if and only if every gene is reachable by a directed path of the
regulatory graph from at least one actuated gene.
\end{corollary}

\begin{proof}
The diagonal entries $A_{ii}=-\gamma_i+\kappa_i(\Gamma_i)_i$ are generically
non-zero, so every state node carries a self-loop; the self-loops form a set
of disjoint cycles covering all nodes, which excludes dilations. Lin's
condition reduces to reachability, and by Remark~\ref{rem:A_structure} the
off-diagonal pattern of $A$ is that of the regulatory graph.
\end{proof}

The independence assumption matters: in the logistic parametrization the
entries of $A$ share thresholds, steepnesses and clause weights, so an entry
can vanish by cancellation, for instance when an activating and a repressing
literal of the same regulator balance in~\eqref{eq:dnf_sensitivity}.
Corollary~\ref{cor:structural_ctrl} is therefore a statement about the
regulatory topology; for a given parameter set, controllability is confirmed
with Theorem~\ref{thm:PBH}.

\begin{theorem}[Popov--Belevitch--Hautus]
\label{thm:PBH}
$(A,B)$ is controllable if and only if
$\operatorname{rank}[\mu I-A,\;B]=N$ for every $\mu\in\mathbb{C}$, i.e.\ no
left eigenvector $v$ of $A$ satisfies $v^{\top}B=0$.
\end{theorem}

For the ring~\eqref{eq:ring}, the eigenvalues~\eqref{eq:ring_eigs} are
distinct and the left eigenvectors are Fourier vectors with no zero entry, so
actuating a single gene makes $(A_{\mathrm{rep}},\mathbf{e}_j)$ controllable
for every $\lambda>0$. More generally, with single-gene actuators, the minimal
number of actuators for structural controllability is the number of source
strongly connected components of the regulatory graph, computable in linear
time by Tarjan's algorithm~\cite{tarjan1972depth}; this is a topology-only
check, available before any parameter is estimated.

\subsection{Pole placement}
\label{subsec:pole_placement}

With $\delta\mathbf{u}=-K\xt$, any gain $K=B^{-1}(A-A_d)$ gives
$A-BK=A_d$, so the closed-loop poles can be placed anywhere. To double the
decay rate while keeping the frequency, $\spec(A_d)=\{-1\pm0.612i\}$, the
choice $A_d=A-0.5\,I_2$ gives $K_{\mathrm{pp}}=I_2$, the gain of minimal
Frobenius norm, since any admissible change $A-A_d$ must lower the trace by
$1$. In MIMO problems the gain is not unique~\cite{kautsky1985robust}: the
companion-form choice $A_d=A_c$ of Remark~\ref{rem:B_distinction}, now with
the correct $B$, places the same poles with $\|K\|_F=3.65$ instead of $1.41$.
On the nonlinear plant from $\mathbf{x}_0=(0.3,1.8)$ both gains converge, but
the companion gain needs $4.7$ times more control effort and would demand a
negative input ($u=-1.75$), so its inputs hit the zero bound during the
transient (Table~\ref{tab:comparison} reports the minimal-norm gain).

\subsection{Linear quadratic regulator}
\label{subsec:lqr}

The LQR minimizes
\begin{equation}
  J=\int_0^\infty\bigl[\xt^{\top}Q\,\xt+\delta\mathbf{u}^{\top}R\,\delta\mathbf{u}\bigr]dt,
  \qquad Q\succ0,\;R\succ0,
  \label{eq:lqr_cost}
\end{equation}
where $Q$ penalizes expression deviations and $R$ inducer usage. The optimal
gain is $K^*=R^{-1}B^{\top}P$, where $P\succ0$ solves the continuous algebraic
Riccati equation
\begin{equation}
  A^{\top}P+PA-PBR^{-1}B^{\top}P+Q=0,
  \label{eq:care}
\end{equation}
obtained from the stable invariant subspace of the Hamiltonian matrix
$\mathcal{H}=\bigl[\begin{smallmatrix}A&-BR^{-1}B^{\top}\\-Q&-A^{\top}\end{smallmatrix}\bigr]$:
if its columns $[V_1;V_2]$ span that subspace, $P=V_2V_1^{-1}$.

With $Q=R=I_2$ and~\eqref{eq:numerical_AB}, the upper-right block of
$\mathcal{H}$ is $-0.25\,I_2$, and
\begin{equation}
  P=\begin{bmatrix}0.914&0.083\\0.083&0.768\end{bmatrix},\qquad
  K^*=\begin{bmatrix}0.457&0.042\\0.042&0.384\end{bmatrix}.
  \label{eq:lqr_Kstar}
\end{equation}
The closed-loop poles are $-0.710\pm0.616i$: the decay rate increases by a
factor $1.42$ and the damping ratio from $0.632$ to $0.755$. With $R$ diagonal,
the LQR tolerates, simultaneously in all input channels, a diagonal
perturbation at the plant input that reduces each gain by up to one half,
increases it arbitrarily or shifts its phase by up to $\pm60^\circ$, as shown by
Safonov and Athans~\cite{safonov1977gain}; this
follows from the return-difference inequality
$\underline{\sigma}\bigl(I+K^*(j\omega I-A)^{-1}B\bigr)\ge1$, whose minimum over
$\omega$ is $1.000$ here. These margins concern uncertainty at the plant input
(inducer delivery and promoter strength), not arbitrary perturbations of $A$
and $B$, and are lost when the state is estimated from noisy
measurements~\cite{doyle1978guaranteed}.

\subsection{$\mathcal{H}_\infty$ state feedback}
\label{subsec:hinf}

To account for disturbances, let
$\dot{\xt}=A\xt+B\,\delta\mathbf{u}+B_w\mathbf{d}$ with $B_w=I_2$ (additive
disturbances on each gene, such as expression noise or model mismatch) and the
performance output $\mathbf{z}=(Q^{1/2}\xt,\,R^{1/2}\delta\mathbf{u})$. Assume
$(A,B)$ stabilizable and $(Q^{1/2},A)$ detectable, as holds here since $B$ is
invertible and $Q\succ0$. For an
attenuation level $\rho>0$, a stabilizing state feedback with
$\|T_{zd}\|_\infty<\rho$ exists if and only if
\begin{equation}
  A^{\top}P_\infty+P_\infty A+Q-P_\infty\bigl(BR^{-1}B^{\top}-\rho^{-2}B_wB_w^{\top}\bigr)P_\infty=0
  \label{eq:hinf_care}
\end{equation}
has a stabilizing solution $P_\infty\succeq0$ (Doyle et al.~\cite{doyle1989state}); then
$K_\infty=R^{-1}B^{\top}P_\infty$ achieves the bound. As $\rho\to\infty$,
Eq.~\eqref{eq:hinf_care} becomes~\eqref{eq:care}. With $Q=R=I_2$ and
$\rho=2.5$, the quadratic term is $(0.25-0.16)I_2=0.09\,I_2$ and
\begin{equation}
  P_\infty=\begin{bmatrix}1.042&0.094\\0.094&0.841\end{bmatrix},\qquad
  K_\infty=\begin{bmatrix}0.521&0.047\\0.047&0.421\end{bmatrix}.
  \label{eq:hinf_K}
\end{equation}
The closed-loop poles are $-0.735\pm0.616i$ and
$\|T_{zd}\|_\infty=1.53<\rho$; the transfer from $\mathbf{d}$ to $\xt$ alone
has norm $1.38$. Smaller $\rho$ means stronger disturbance rejection and
larger gains, i.e.\ more inducer.

\subsection{Comparison on the nonlinear plant}
\label{subsec:comparison_study}

\begin{figure*}[t]
  \centering
  \includegraphics[width=\textwidth]{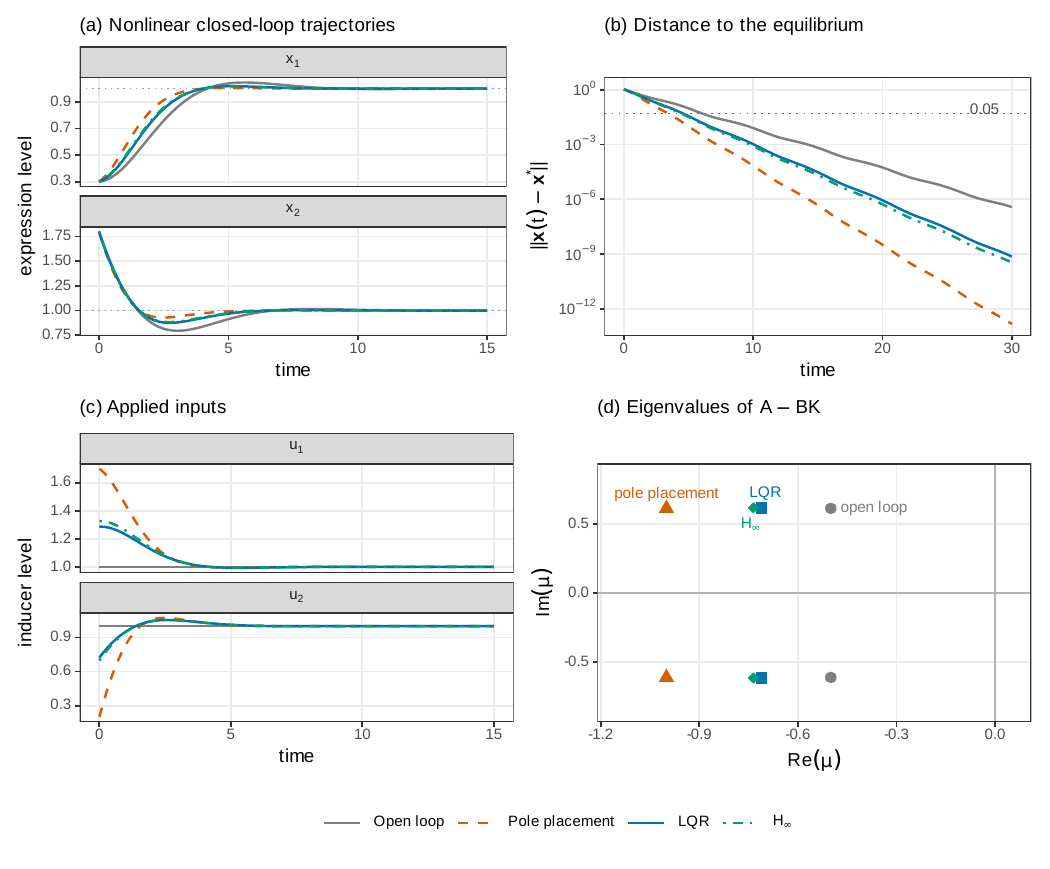}
  \caption{Open loop, pole placement ($K_{\mathrm{pp}}=I_2$), LQR and
    $\mathcal{H}_\infty$ state feedback on the nonlinear
    oscillator~\eqref{eq:controlled_oscillator} from $\mathbf{x}_0=(0.3,1.8)$.
    (a)~Trajectories. (b)~Distance to $\mathbf{x}^*$ (log scale) with the
    tolerance $0.05$ used for $t_s$. (c)~Applied inputs
    $\mathbf{u}=\mathbf{u}^*-K\xt$. (d)~Eigenvalues of $A-BK$.}
  \label{fig:lqr_sim}
\end{figure*}

Table~\ref{tab:comparison} and Fig.~\ref{fig:lqr_sim} compare the four
strategies on the nonlinear plant~\eqref{eq:controlled_oscillator} from
$\mathbf{x}_0=(0.3,1.8)$, integrated with \texttt{lsoda} from the R package
\texttt{deSolve}~\cite{soetaert2010desolve}. The inputs are clipped at zero,
but the clipping is never active: the smallest applied inputs are $0.20$ (pole
placement), $0.72$ (LQR) and $0.70$ ($\mathcal{H}_\infty$). Pole placement
settles fastest at the highest effort; LQR and $\mathcal{H}_\infty$ give
similar transients with $21\%$ and $25\%$ of that effort.

\begin{table}[t]
\caption{Control strategies on the nonlinear oscillator from
  $\mathbf{x}_0=(0.3,1.8)$. $t_s$: last time with
  $\|\mathbf{x}(t)-\mathbf{x}^*\|>0.05$ on the grid $\Delta t=0.01$;
  $\mathcal{E}=\int_0^{t_s}\|\delta\mathbf{u}(t)\|^2dt$ (trapezoidal rule).}
\label{tab:comparison}
\begin{ruledtabular}
\begin{tabular}{lcccc}
Strategy & $\|K\|_F$ & Poles & $t_s$ & $\mathcal{E}$\\
\colrule
Open loop & -- & $-0.5\pm0.612i$ & $6.06$ & $0$\\
Pole placement & $1.414$ & $-1\pm0.612i$ & $3.42$ & $0.694$\\
LQR & $0.600$ & $-0.710\pm0.616i$ & $4.58$ & $0.143$\\
$\mathcal{H}_\infty$, $\rho=2.5$ & $0.673$ & $-0.735\pm0.616i$ & $4.44$ & $0.177$\\
\end{tabular}
\end{ruledtabular}
\end{table}

\subsection{Certified basin of attraction on the nonlinear plant}
\label{subsec:basin}

A linear design is only locally valid on the nonlinear plant. With
multiplicative inputs, the closed-loop residual has two parts. Write
$f_i$ for the logistic literal acting on gene $i$, $\lambda_i$ for its
steepness, $s_i$ for its signed deviation and $\ell_i$ for its affine
surrogate. With $\delta\mathbf{u}=-K\xt$, the closed loop
of~\eqref{eq:controlled_oscillator} reads
$\dot{\xt}=(A-BK)\xt+\boldsymbol{\varepsilon}_{\mathrm{cl}}(\xt)$ with
\begin{equation}
  \varepsilon_{\mathrm{cl},i}
  =\kappa_iu_i^*\bigl[f_i-\ell_i\bigr]
  -\kappa_i(K\xt)_i\bigl[f_i-f_i(\mathbf{x}^*)\bigr].
  \label{eq:eps_cl}
\end{equation}
The first term is cubic in $\xt$ by Proposition~\ref{prop:error_bound}; the
second, an input--state cross term, is quadratic, since
$|f_i-\tfrac12|=\tfrac12\tanh(\lambda_i|s_i|/2)\le\lambda_i|s_i|/4$. For
additive inputs it is absent.

\begin{theorem}[Certified basin under LQR feedback]
\label{thm:basin}
Consider an $N$-gene system $\dot x_i=\kappa_iu_if_i(x_{j(i)})-\gamma_ix_i$ in
which each gene has a single logistic regulator $j(i)$, with nominal inputs
$\mathbf{u}^*>0$ and an equilibrium $\mathbf{x}^*$ at which every regulator
sits at its threshold, $x^*_{j(i)}=\theta_{j(i)}$. Let $A$ and
$B=\diag(\kappa_i/2)$ be the matrices of~\eqref{eq:design_model}, $P$ the
solution of~\eqref{eq:care} with $Q\succ0$, $K=R^{-1}B^{\top}P$, and
\begin{gather*}
  \mu_{\min}=\eigmin(Q+K^{\top}RK),\qquad
  c_2=\|K\|\max_i\tfrac{\kappa_i\lambda_i}{4},\\
  c_3=\tfrac{1}{48}\Bigl[\textstyle\sum_i\kappa_i^2u_i^{*2}\lambda_i^6\Bigr]^{1/2},
\end{gather*}
\begin{equation}
  r^*=\frac{-c_2+\sqrt{c_2^2+2c_3\mu_{\min}/\|P\|}}{2c_3}.
  \label{eq:basin_radius}
\end{equation}
If $\|K\|\,r^*<\min_iu_i^*$, every trajectory of the nonlinear closed loop
$\mathbf{u}=\mathbf{u}^*-K(\mathbf{x}-\mathbf{x}^*)$ that starts in
\begin{equation}
  \mathcal{B}_{\mathrm{cert}}=\bigl\{\mathbf{x}:\;\xt^{\top}P\,\xt<\eigmin(P)\,(r^*)^2\bigr\}
  \label{eq:basin_set}
\end{equation}
remains in $\mathcal{B}_{\mathrm{cert}}$ and converges exponentially to
$\mathbf{x}^*$. Norms are Euclidean norms and the induced matrix norms.
\end{theorem}

\begin{proof}
With $V=\xt^{\top}P\xt$, Eq.~\eqref{eq:care} and $K=R^{-1}B^{\top}P$ give
$\dot V=-\xt^{\top}(Q+K^{\top}RK)\xt+2\xt^{\top}P\boldsymbol{\varepsilon}_{\mathrm{cl}}$.
For $\|\xt\|=r$, $|s_i|\le r$, so by~\eqref{eq:error_bound}
and~\eqref{eq:eps_cl}, $\|\boldsymbol{\varepsilon}_{\mathrm{cl}}\|\le c_3r^3+c_2r^2$, and
$\dot V\le-r^2\bigl[\mu_{\min}-2\|P\|(c_2r+c_3r^2)\bigr]$. The bracket is
positive for $0<r<r^*$ by definition of $r^*$. In $\mathcal{B}_{\mathrm{cert}}$,
$\|\xt\|^2\le V/\eigmin(P)<(r^*)^2$, so the inputs
$u_i^*-(K\xt)_i\ge u_i^*-\|K\|r^*$ stay positive and the closed loop is the
smooth system analyzed above. Every sub-level set $\{V\le c'\}$ with
$c'<\eigmin(P)(r^*)^2$ lies in $\{\|\xt\|<r^*\}$, where $\dot V<0$ except at
$\xt=0$; it is therefore positively invariant, and so is their union
$\mathcal{B}_{\mathrm{cert}}$. On $\{V\le\alpha\,\eigmin(P)(r^*)^2\}$ with
$\alpha\in(0,1)$, $\|\xt\|\le\sqrt{\alpha}\,r^*$ and
$2\|P\|(c_2\|\xt\|+c_3\|\xt\|^2)\le\sqrt{\alpha}\,\mu_{\min}$, hence
$\dot V\le-(1-\sqrt{\alpha})\,\mu_{\min}V/\|P\|$ and $V$ decays exponentially.
\end{proof}

For the oscillator, $\mu_{\min}=1.133$, $\|P\|=0.952$, $\eigmin(P)=0.730$,
$\|K^*\|=0.476$, $c_3=\sqrt{2^6+3^6}/48=0.587$ and $c_2=0.476\times0.75=0.357$,
so $r^*=0.748$ and $\|K^*\|r^*=0.36<1$. Omitting the cross term, as would be
legitimate for additive inputs, would give the larger value
$\sqrt{\mu_{\min}/(2\|P\|c_3)}=1.007$.

\begin{figure*}[t]
  \centering
  \includegraphics[width=\textwidth]{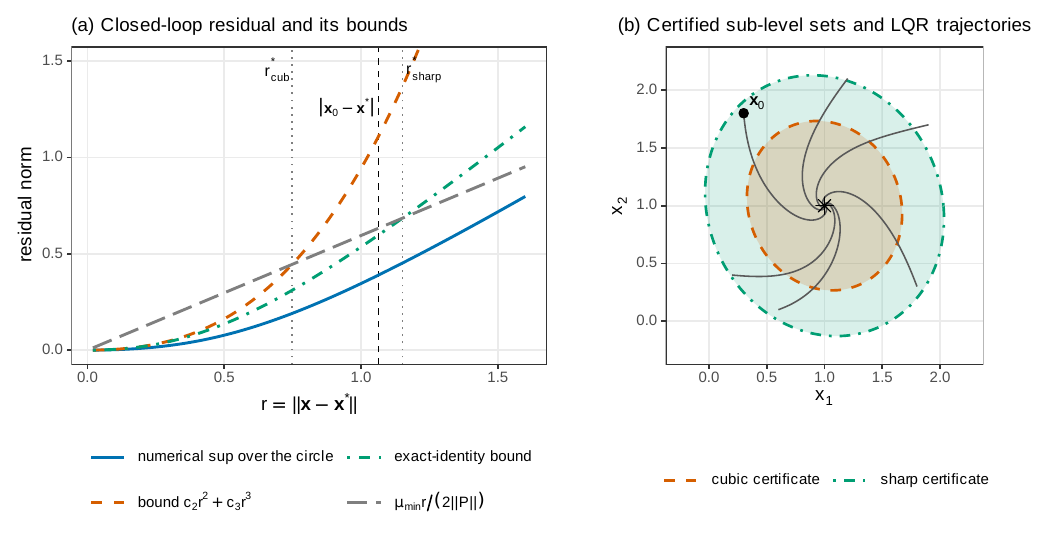}
  \caption{Certified basin of the LQR closed loop (Theorem~\ref{thm:basin},
    $Q=R=I_2$, parameters of Table~\ref{tab:params}).
    (a)~Maximum of $\|\boldsymbol{\varepsilon}_{\mathrm{cl}}\|$ over the circle
    $\|\mathbf{x}-\mathbf{x}^*\|=r$ (numerical), the bound $c_2r^2+c_3r^3$,
    the exact-identity bound of Remark~\ref{rem:basin_numerical} and the
    dissipation budget $\mu_{\min}r/(2\|P\|)$; their intersections give
    $r^*=0.748$ and $r^*_{\mathrm{sharp}}=1.151$. The dashed line marks
    $\|\mathbf{x}_0-\mathbf{x}^*\|=1.063$.
    (b)~Certified sub-level sets~\eqref{eq:basin_set} and nonlinear closed-loop
    trajectories; $\mathbf{x}_0=(0.3,1.8)$ lies in the sharp set.}
  \label{fig:basin_certified}
\end{figure*}

\begin{remark}[Sharper certificate]
\label{rem:basin_numerical}
Replacing the cubic envelope by the exact identity~\eqref{eq:exact_abs} and the
cross-term bound by $\tfrac12\tanh(\lambda_ir/2)$, i.e.
\begin{equation*}
  \|\boldsymbol{\varepsilon}_{\mathrm{cl}}\|\le
  \Bigl[\sum_i\kappa_i^2u_i^{*2}g(\lambda_ir)^2\Bigr]^{1/2}
  +\|K\|\,r\max_i\frac{\kappa_i}{2}\tanh\frac{\lambda_ir}{2},
\end{equation*}
the same argument applies, because both terms divided by $r$ increase with
$r$. The cross-term bound is exact for the logistic factor,
$|f_i-\tfrac12|=\tfrac12\tanh(\lambda_i|s_i|/2)$, and no directional estimate
is needed. The radius becomes $r^*_{\mathrm{sharp}}=1.151$ (keeping the linear
bound $\lambda_ir/4$ for the cross term would give $0.887$), with
$\|K^*\|r^*_{\mathrm{sharp}}=0.55<1$. The initial condition
$\mathbf{x}_0=(0.3,1.8)$, at distance $1.063$, has $V(\mathbf{x}_0)=0.846$,
below the sharp level $\eigmin(P)(r^*_{\mathrm{sharp}})^2=0.968$ but above the
cubic level $0.408$: its convergence is certified by the sharp version only
(Fig.~\ref{fig:basin_certified}). Both certificates are conservative: on
circles of radius up to $2.5$ around $\mathbf{x}^*$, $\dot V$ evaluated on the
nonlinear closed loop remains negative.
\end{remark}

\subsection{Quenching the repressilator oscillation}
\label{subsec:repressilator_control}

For the ring~\eqref{eq:ring} with $N=3$, $\kappa=1$, $\gamma=0.5$, $\theta=1$,
Proposition~\ref{prop:ring} gives $\lambda^*=4$. At $\lambda=5$, the
eigenvalues are $-1.75$ and $0.125\pm1.083i$, and the equilibrium is
surrounded by a stable limit cycle with $x_i\in[0.589,1.411]$ and period
$7.18$. The imaginary part of the unstable pair would suggest $5.80$; the
limit-cycle period is instead within $1\%$ of the period
$2\pi/(\gamma\sqrt3)=7.26$ of the Hopf frequency~\eqref{eq:hopf_freq}.

\begin{figure*}[t]
  \centering
  \includegraphics[width=\textwidth]{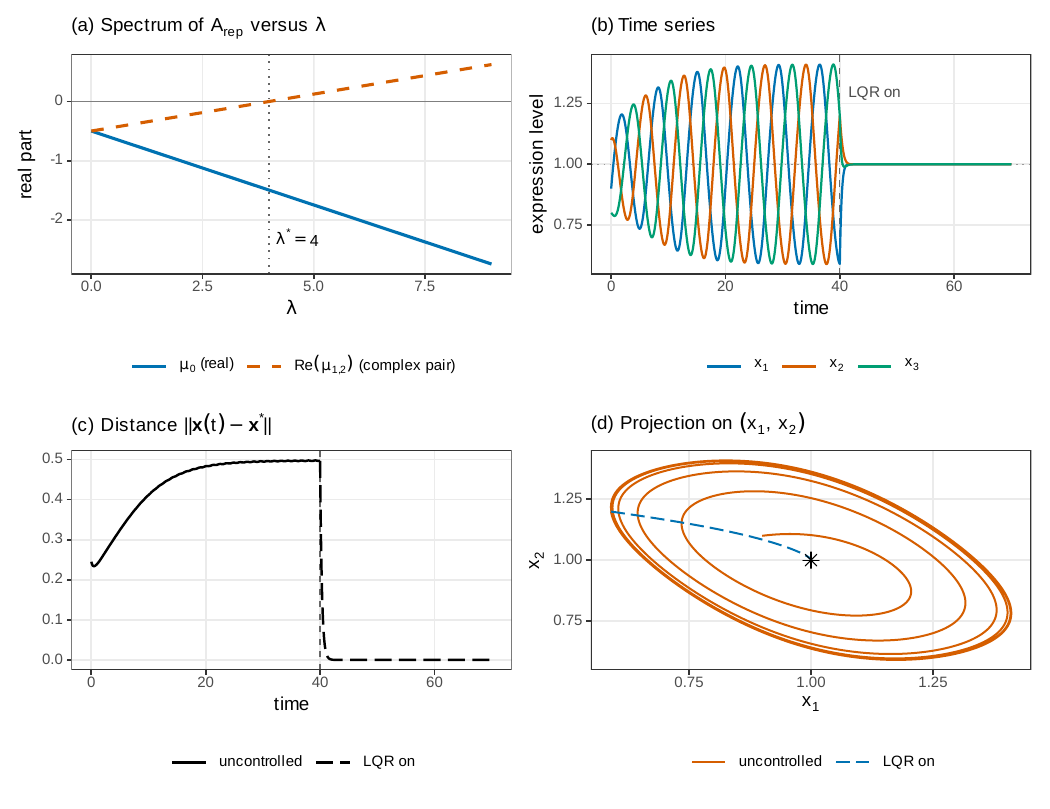}
  \caption{Three-gene logistic repressilator, $\kappa=1$, $\gamma=0.5$,
    $\theta=1$. (a)~Real parts of the eigenvalues of $A_{\mathrm{rep}}$ versus
    $\lambda$; the complex pair crosses at $\lambda^*=4$.
    (b--d)~At $\lambda=5$, free oscillation from $\mathbf{x}_0=(0.9,1.1,0.8)$,
    then LQR ($Q=I_3$, $R=0.1\,I_3$, additive inputs) switched on at $t=40$:
    time series, distance to $\mathbf{x}^*=(1,1,1)$ and projection on
    $(x_1,x_2)$.}
  \label{fig:repressilator}
\end{figure*}

To quench the oscillation, we add direct inputs,
$\dot x_i=\kappa f^-(x_{i-1})-\gamma x_i+u_i$, so $B=I_3$ and the closed-loop
residual has no cross term. Because $A_{\mathrm{rep}}$ is normal, the LQR with
$Q=I_3$ and $R=r_uI_3$ acts mode by mode: the closed-loop eigenvalues are
$i\operatorname{Im}\mu_k-\sqrt{(\operatorname{Re}\mu_k)^2+1/r_u}$. With
$r_u=0.1$ they are $-3.614$ and $-3.165\pm1.083i$. Switching the controller on
after the trajectory has reached the limit cycle brings it within $10^{-3}$ of
$\mathbf{x}^*$ in $1.96$ time units (Fig.~\ref{fig:repressilator}). By
Sec.~\ref{subsec:controllability}, a single actuated gene would also suffice
for controllability. Unlike the inducers of Sec.~\ref{subsec:controlled},
these inputs are signed: they range over $[-0.66,\,1.34]$, a positive $u_i$
standing for extra production from an inducible copy of gene $i$ and a
negative one for induced degradation (e.g.\ by a degron). With production
only, i.e.\ $u_i$ clipped at zero, the oscillation is still quenched, more
slowly: the distance to $\mathbf{x}^*$ falls below $10^{-3}$ after $7.68$ time
units.

\section{Conclusion}
\label{sec:conclusion}

The logistic surrogate of a Hill function, matched by $\lambda=n/\theta$, admits
an affine approximation whose error is known in closed form,
$\tfrac12[\tanh(\lambda s/2)-\lambda s/2]$, with the asymptotically sharp
envelope $|\lambda s|^3/48$. Products and De~Morgan combinations of such
factors linearize into an explicit affine system
$\dot{\mathbf{x}}=A\mathbf{x}+\mathbf{b}$ for any regulatory logic in
disjunctive normal form, whose matrix displays the signed regulatory graph and
whose equilibrium error is given exactly by
$-A^{-1}\boldsymbol{\varepsilon}(\mathbf{x}^*)$.

The benchmarks show both the reach and the limits of the reduction. It is
accurate when the operating point lies within $|\lambda s|\lesssim1.34$ of the
thresholds, as for the auto-repressor; it is not when a regulator is strongly
saturated, as for the activation factor of the two-gene caricature
($\lambda s=3.07$, $16\%$ equilibrium error) or the self-inhibition of the
mutually activating pair ($\lambda s=2.59$, $13\%$). In both cases the exact
identity quantifies the discrepancy, and the remedy is to center the
expansion at the operating point.

For cyclic repressilators, the circulant structure gives the whole spectrum,
the even/odd dichotomy, the cascade of mode crossings and the Hopf frequency
$\gamma\tan(\pi/N)$. These recover the secant condition with an explicit loop
gain and are exact for the nonlinear ring when $\theta=\kappa/(2\gamma)$, as
confirmed by simulation; otherwise the surrogate threshold must be replaced by
the exact condition of Corollary~\ref{cor:ring_exact}.

Finally, the affine model supports standard state-feedback design, provided
that the input matrix is the Jacobian with respect to the inputs. Pole
placement, LQR and $\mathcal{H}_\infty$ gains all stabilize the nonlinear
oscillator, and the Lyapunov certificate of Theorem~\ref{thm:basin}, which
accounts for the input--state cross term of multiplicative inputs, certifies a
region that contains the tested initial condition when the exact error
identity is used. Natural extensions are delays, which the logistic
parametrization keeps explicit; second-order (quadratic) surrogates based
on~\eqref{eq:and_second_order}; stochastic versions of the affine model, for
instance Langevin approximations that include transcriptional
bursting~\cite{kursawe2025efficient}; and expansions centered at saturated
operating points.

\begin{acknowledgments}
This research received no specific grant from any funding agency in the
public, commercial, or not-for-profit sectors.
\end{acknowledgments}

\section*{Author Declarations}
\subsection*{Conflict of Interest}
The author has no conflicts to disclose.

\subsection*{Author Contributions}
\textbf{Ismail Belgacem}: Conceptualization (lead); Formal analysis (lead);
Methodology (lead); Software (lead); Visualization (lead); Writing -- original
draft (lead); Writing -- review \& editing (lead).

\section*{Data Availability Statement}
The R scripts that reproduce all figures and numerical values of this article
are available from the corresponding author upon reasonable request.

\appendix
\section{Boolean-to-logistic translation}
\label{app:boolean_logistic}

The regulatory function $\Phi_i$ of~\eqref{eq:ode_0} is the logistic image of
a Boolean rule $\varphi_i$, defined recursively as follows (see
Ref.~\onlinecite{belgacem2026mbs} for the modeling framework).

\begin{itemize}[leftmargin=*]
  \item Constants: $\Phi(\textsc{False})=0$, giving pure decay
    $\dot x_i=-\gamma_ix_i$, and $\Phi(\textsc{True})=1$, giving
    constitutive expression with steady state $\kappa_i/\gamma_i$.
  \item Literals: $\Phi(x_j)=f^+(x_j;\theta_j,\lambda_j)$ and
    $\Phi(\lnot x_j)=f^-(x_j;\theta_j,\lambda_j)=1-f^+(x_j;\theta_j,\lambda_j)$.
  \item AND: $\Phi(C_1\wedge C_2)=\Phi(C_1)\,\Phi(C_2)$.
  \item OR:
    \begin{equation}
      \Phi\Bigl(\bigvee_{k=1}^{m}C_k\Bigr)=1-\prod_{k=1}^{m}\bigl(1-\Phi(C_k)\bigr),
      \label{eq:demorgan_app}
    \end{equation}
    the De~Morgan form of $\lnot(\lnot C_1\wedge\cdots\wedge\lnot C_m)$.
\end{itemize}

Formula~\eqref{eq:demorgan_app} is the probabilistic sum of fuzzy logic, i.e.\
the probability that at least one of $m$ independent events
occurs~\cite{feller1971introduction}; for two literals it coincides with the
multilinear interpolation $x_1+x_2-x_1x_2$ of Wittmann et
al.~\cite{wittmann2009transforming}. Unlike an additive translation, it keeps
$\Phi_i\in(0,1)$ whatever the number of active pathways, so the box
$\prod_i[0,\kappa_i/\gamma_i]$ is positively invariant and attracting for
model~\eqref{eq:ode_0}. Arbitrary combinations of AND, OR and NOT are first
written in disjunctive normal form and then translated clause by clause,
which covers the regulatory logics of developmental and synthetic
networks~\cite{albert2003topology,nielsen2016genetic}. When several clauses
share a regulator, $\Phi_i$ is not the multilinear extension of $\varphi_i$;
Theorem~\ref{thm:dnf_linear} applies to $\Phi_i$ as defined here. The
translation therefore depends on the formula and not only on the Boolean
function: $a\vee(a\wedge b)$ and $a$ agree on $\{0,1\}^2$ but not inside the
unit square, so a canonical form, such as a minimal DNF, must be fixed before
translating. A DNF can have exponentially many clauses in the number of
regulators, but regulatory rules usually involve few inputs, and the cost of
the construction is that of the chosen DNF.

\bibliography{mybibfile}

\end{document}